\documentclass[11pt,letterpaper]{article}
\usepackage[margin=1in]{geometry}
\usepackage{amsmath,amsfonts,amssymb,amsthm,enumitem,graphicx,xcolor,booktabs}
\usepackage{cite}
\usepackage{hyperref}
\usepackage{cleveref}
\numberwithin{equation}{section}
\newenvironment{keywords}{\par\smallskip\noindent\small\textbf{Keywords.} }{\par}
\newenvironment{MSCcodes}{\par\smallskip\noindent\small\textbf{MSC codes.} }{\par}
\hypersetup{hidelinks,pdftitle={Error-controlled singular periodic Green's function tables for reduced-embedding FFT superposition},pdfauthor={Fangzhou Ai, Jiawei Duan, and Vitaliy Lomakin}}
\newtheorem{prop}{Proposition}
\newtheorem{thm}{Theorem}
\newtheorem{cor}{Corollary}

\newcommand{\rr}{\mathbf{r}}
\newcommand{\LL}{\mathbf{L}}
\newcommand{\ii}{\mathbf{i}}
\newcommand{\kk}{\mathbf{k}_{B}}
\newcommand{\xh}{\hat{\mathbf{x}}}
\newcommand{\yh}{\hat{\mathbf{y}}}
\newcommand{\zh}{\hat{\mathbf{z}}}
\newcommand{\Gp}{G^{p}}
\newcommand{\Qp}{Q^{p}}
\newcommand{\Ghat}{\widehat{G}_{0}}

\newcommand{\bo}{\mathcal{O}}
\newcommand{\erfc}{\operatorname{erfc}}
\newcommand{\DER}{D_{\mathrm{ER}}}
\newcommand{\OER}{\Omega_{\mathrm{ER}}}

\newcommand{\ord}{\mu}            % interpolation order
\newcommand{\Gc}{\bar{G}^{p}}       % complete PGF (PGF with the self-potential at lattice vectors)

\crefname{prop}{proposition}{propositions}
\crefname{thm}{theorem}{theorems}
\crefname{cor}{corollary}{corollaries}
\title{Error-controlled singular periodic Green's function tables for reduced-embedding FFT superposition}
\author{Fangzhou Ai\textsuperscript{1,3}\qquad Jiawei Duan\textsuperscript{2,3}\qquad Vitaliy Lomakin\textsuperscript{1,3}}
\date{}
\begin{document}
\maketitle
\vspace{-2em}
\begin{center}\small
\textsuperscript{1}Department of Electrical and Computer Engineering\\
\textsuperscript{2}Program in Materials Science and Engineering\\
\textsuperscript{3}Center for Memory and Recording Research\\
University of California San Diego, La Jolla, CA 92093, USA\\[3pt]
\href{mailto:faai@ucsd.edu}{\texttt{faai@ucsd.edu}}\quad
\href{mailto:jduan@ucsd.edu}{\texttt{jduan@ucsd.edu}}\quad
\href{mailto:vlomakin@ucsd.edu}{\texttt{vlomakin@ucsd.edu}}
\end{center}
\begin{abstract}
We present an FFT-based method for evaluating periodic Green's function (PGF)
sums at nonuniform, collocated sources and observers in one, two, or three
periodic directions. A single uniform grid represents all periodic images.
We construct the complete kernel table using direct formulas for on-axis,
on-plane, and self-potential entries, including the no-phase static limit.
Bloch phase compensation makes the convolution cyclic in each periodic
direction, reducing the FFT array size by factors of up to two, four, and
eight for one, two, and three periodic directions, respectively.
Local corrections replace the interpolated contributions of nearby images
with their exact free-space contributions, including the Bloch phases.
We derive truncation estimates and bound the effect of table errors on
the computed potentials. After preprocessing, each evaluation costs
$\bo(N\log N)$ for $N$ sources, fixed interpolation order, $\bo(N)$ grid
nodes, and $\bo(N)$ near interactions. In a triply periodic Laplace problem
with 20 million sources on two concentric spheres, the cyclic embedding
accelerates GPU potential evaluation by a factor of 4.1 and reduces
additional solver memory by a factor of 3.5 relative to a padded FFT
on the same physical grid.
\end{abstract}



\section{Introduction}
\label{sec:intro}
Periodic Green's functions (PGFs), denoted $\Gp$, arise in periodic problems {of} physics and
engineering, including wave propagation, electromagnetics, micromagnetics, and solid-state
physics~\cite{linton2010,barnett2011,lomakin2005,ai2025periodic}.
{A common task is to compute the potential {of} $N$ sources
in a unit cell of an infinite periodic array, with the observers
at the same points~\cite{ai2024fftpim,chang2011,ai2025periodic}{; it}
is a superposition sum whose kernel is the PGF.}
{The points may form a uniform grid, as in finite-difference schemes, for example in
micromagnetics~\cite{fu2016,lebecki2008}, or be distributed non-uniformly, in a volume or on
surfaces, as in volume and surface integral-equation solvers~\cite{li2012gpu}.}
Direct superposition scales as $\bo(N^2)$, whereas FFT-based {methods, which transfer the
sources to a uniform grid and evaluate the grid interactions by} convolution{,} {cost}
$\bo(N \log N)$~\cite{goodman1991,phillips1997,chew1997,bleszynski1996,li2010pim}.
{This requires the kernel to} be tabulated on the {uniform grid}, {with}
\emph{every} table entry, including singular ones, supplied in {an FFT-compatible form}.

\begingroup\ignorespaces
For non-uniform sources, the FFT periodic interpolation method (FFT-PIM)
of~\cite{ai2024fftpim} splits the PGF into a near-zone part, which contains the unit cell and a
few layers of image cells {and} is handled by an FFT-based method with local
correction~\cite{bleszynski1996,phillips1997}, and {a} far-zone part{, which
contains all remaining images and} is interpolated from a sparse grid~\cite{li2010pim}. The
splitting avoids the singular points of the PGF {at the cost of image sums in every entry of
the near-zone table, a nonperiodic near-zone kernel whose table must be mirrored, a second pair
of grids for the far zone, and an additional accuracy parameter, the number of near-zone image
layers}.
Ewald-type fast summation methods {instead} split the kernel into {real- and} reciprocal-space
parts~\cite{shamshirgar2021}.

{Here} the near- and far-cell splitting is removed{: the} PGF is computed completely
on a single uniform grid, so one table accounts for all periodic images. 
\par\endgroup

Nonsingular periodic and quasi-periodic Green's function entries are well studied through
lattice-sum, Ewald, shifted-source, interpolation, and FFT-based
methods~\cite{jordan1986,oroskar2006,capolino2007,valerio2007,linton2010,vanorden2009,zhang2018,bruno2014,bruno2019,pei2023,shamshirgar2021,ai2024fftpim}{,
also {for} periodic magnetic-field and scalar-potential
computations}~\cite{chang2011,lebecki2008,bruckner2021,ai2025periodic}. {
On the periodic axis or plane, a Floquet series can lose exponential convergence
even when the kernel is finite. Classical Ewald formulas evaluate non-self
on-plane entries directly and yield the self term after subtraction of the
free-space singularity~\cite{jordan1986,oroskar2006}. Other established results
include one-dimensional on-axis formulas at rational offsets~\cite{mazor2017}
and static lattice Green's function (LGF) representations~\cite{marshall2000}.
For FFT superposition, the challenge is to cover every grid offset, including
the no-phase static periodic (NPSP) case, and to control how entrywise errors
affect the computed potential.}

{We combine these results with an arbitrary-offset Lerch formula, a
paired-distance Bessel series, and a digamma identity~\cite{dlmf} to construct
the complete table without nearby-offset extrapolation.}

The contributions of this paper are as follows.
\begin{enumerate}
\item {We formulate the superposition sum for non-uniform sources and co-located observers in
  a periodic unit cell and evaluate it with a complete PGF table on a single uniform grid, without
  near- and far-cell splitting{: the sources are projected onto the grid, the periodic
  grid-to-grid superposition is evaluated by FFT, and the potential is interpolated back}. The singular near interactions are corrected with the free-space terms of the direct
  interaction and of {all required phase-shifted near} images, and the PGF table is not modified.}
\item We give direct, convergent formulas for the singular PGF and LGF entries needed in \mbox{one-,}
  \mbox{two-,} and three-dimensional kernel tables{, and we} assemble them with nonsingular
  Floquet, Ewald, and LGF representations into a complete cyclic table for FFT superposition{,
  identifying the} fixed-parameter quantities that can be cached during repeated table
  construction.
\item {We show that{, with the complete table,} the periodic grid-to-grid superposition
  requires no table mirroring in the periodic directions, directly when no phase shift is present
  and through Bloch-envelope phase compensation~{\cite{bloch1929}} otherwise, which reduces
  operations and memory by factors of up to two, four, and eight.} {For sources on a uniform
  grid, this is the gain of the complete computation; for non-uniform points, it is the gain of the
  FFT stage.}
\item We derive formula-level truncation estimates, complete-table convergence statements, and
  table-to-convolution error bounds{, and we carry these bounds over to the potential at the
  non-uniform points}.
\item {We validate the singular formulas against quadratic-fit extrapolation, confirm the
  truncation and end-to-end error bounds, and benchmark memory, runtime, and singular-entry
  cost on grids up to $512^3$. For non-uniform points, we verify how the error depends on
  grid spacing and interpolation order {and report GPU runtime and memory: for $2\times10^7$ points on a
  thin spherical shell, the runtime improves by a factor of 4.1 and the solver memory by 3.5, and
  the gains are smaller for points that fill a volume}.}
\end{enumerate}

{The paper is organized as follows. \Cref{sec:formulation} formulates the superposition
sum{, \cref{sec:pgf} gives the PGF with its singular entries, \cref{sec:nonuniform} the method
for non-uniform points, \cref{sec:grid} the periodic grid-to-grid superposition,
\cref{sec:error} the error analysis and complexity, and \cref{sec:results} the numerical
results}.}

\section{{Superposition sum in a periodic unit cell}}
\label{sec:formulation}
\begin{figure}[tbp]
\centering
\includegraphics[width=0.9\textwidth]{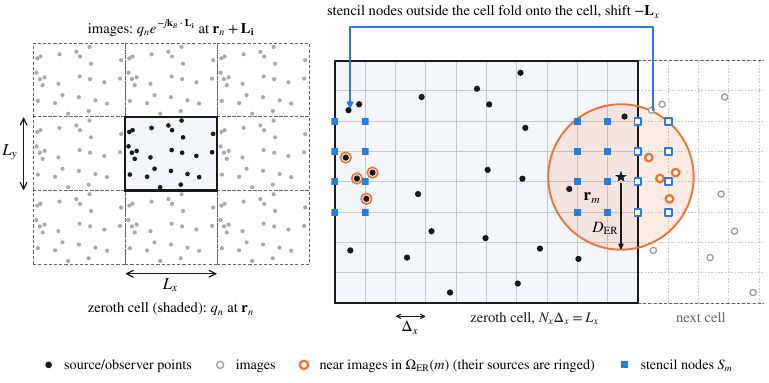}
\caption{{Left: non-uniform sources and co-located observers in the zeroth unit cell of a
two-dimensional periodic array, with their images in the neighboring cells. Right: auxiliary
uniform grid spanning one period, the interpolation stencil of an observer next to a periodic
face, which wraps to the opposite side of the cell, and the error-correction region of radius
$\DER$ around the observer. The part of the region outside the cell contains images of
the sources next to the opposite face{, which} enter the singularity extraction with
their phase factor.}}
\label{fig:schematic}
\end{figure}

Consider a unit cell {of an infinite periodic array in free space} that contains $N$
source/observer points with coordinates $\rr_n$, $n \in [1,N]$, and source strengths $q_n$.
{The points are non-uniform: their positions are arbitrary, as for the nodes of an
unstructured mesh, the quadrature points of an integral-equation discretization, or a set of
particles. {Points on a uniform grid are a special case, for which only the grid-to-grid step of
\cref{sec:grid} is needed.} The observers are co-located with the sources (\cref{fig:schematic}, left){, and the
potential at the $N$ points, the quantity computed in this paper, is the periodic superposition
sum}}
\begin{equation}
\label{eq:sum}
{u(\rr_m) = \sum_{\substack{n=1\\ n\neq m}}^{N} \Gp(\rr_m-\rr_n)\, q_n \;+\; \Qp q_m ,
\qquad m\in[1,N].}
\end{equation}
{Here $\Gp$ is the PGF, which contains the contributions of a source and of all its periodic
images, and $\Qp$ is the self-potential; both are defined below.} {The first term
is the contribution of all other sources and their images{, and the second that}
of the images of source $m$ itself: a source does not contribute to its own
potential, but its periodic images do. Direct evaluation requires
$\bo(N^2)$ {PGF evaluations} at the non-uniform offsets $\rr_m-\rr_n${; the} method of
\cref{sec:nonuniform,sec:grid} {under the assumptions of \cref{sec:err_cost} uses, after preprocessing,} $\bo(N\log N)$ operations and requires the PGF
only at the offsets of a uniform grid.}

{We consider long-range Coulombic interactions, which} arise in
electrostatic, magnetostatic, and gravitational problems. In free space, the nonperiodic Green's
function is $G_0(\rr) = \exp(-jk_0|\rr|)/(4\pi|\rr|)${, where the wave number $k_0$ allows
for free-space propagation}. Without loss of generality, {the periodic directions are $\hat{x}$ for one-dimensional,
$\hat{x}$ and $\hat{y}$ for two-dimensional, and $\hat{x}$, $\hat{y}$, and $\hat{z}$ for
three-dimensional periodicity}{, with
the periods $L_x$, $L_y$, and $L_z$}. We allow phase shifts along the periodic directions through
the wave numbers $k_{x0}$, $k_{y0}$, and $k_{z0}$. {The image of source $n$ in the cell
displaced by the lattice vector $\LL_{\ii} = i_xL_x\xh + i_yL_y\yh + i_zL_z\zh$, with the
multi-index $\ii = (i_x,i_y,i_z)$ restricted to the periodic directions, is at
$\rr_n+\LL_{\ii}$ and has strength $q_n e^{-j\kk\cdot\LL_{\ii}}$, where
$\kk = k_{x0}\xh + k_{y0}\yh + k_{z0}\zh$ is the Bloch wave vector.} The resulting PGF {is}
\begin{equation}
\label{eq:pgf}
{\Gp(\rr) = \sum_{\ii} e^{-j\kk\cdot\LL_{\ii}}\, G_0(\rr-\LL_{\ii}) ,}
\end{equation}
{denoted $G^p_{1D}$, $G^p_{2D}$, or $G^p_{3D}$} {by its number of periodic
directions.} {{It} is quasi-periodic,
\begin{equation}
\label{eq:quasi}
\Gp(\rr+\LL_{\ii}) = e^{-j\kk\cdot\LL_{\ii}}\,\Gp(\rr),
\end{equation}
and has the singularity ${e^{-j\kk\cdot\LL_{\ii}}}G_0(\rr-\LL_{\ii})$ at every lattice vector. The
self-potential {is}
\begin{equation}
\label{eq:Qp}
\Qp = \lim_{\rr\to\mathbf{0}} \bigl[\Gp(\rr) - G_0(\rr)\bigr] ,
\end{equation}
{that is,} the series \cref{eq:pgf} at $\rr=\mathbf{0}$ without its zero-index
term. It is the regular part of the PGF at zero offset and one of the singular entries
evaluated in \cref{sec:pgf}.}

\begingroup\ignorespaces
It is convenient to combine the two terms of \cref{eq:sum}. Let $\Ghat(\rr) = G_0(\rr)$ for
$\rr\neq\mathbf{0}$ and $\Ghat(\mathbf{0})=0$ denote the punctured free-space kernel, and define
the complete PGF
\begin{equation}
\label{eq:complete}
\bar{G}^{p}(\rr) = \sum_{\ii} e^{-j\kk\cdot\LL_{\ii}}\, \Ghat(\rr-\LL_{\ii})
= \begin{cases}
\Gp(\rr), & \rr \neq \LL_{\ii}\ \text{for all}\ \ii,\\[2pt]
e^{-j\kk\cdot\LL_{\ii}}\,\Qp, & \rr = \LL_{\ii}.
\end{cases}
\end{equation}
{It satisfies} \cref{eq:quasi} at all offsets,
including the lattice vectors{, and with it} \cref{eq:sum} reads
\begin{equation}
\label{eq:sumT}
u(\rr_m) = \sum_{n=1}^{N} \bar{G}^{p}(\rr_m-\rr_n)\, q_n , \qquad m\in[1,N].
\end{equation}
The sums in \cref{eq:pgf,eq:complete} are understood through the convergent
representations of \cref{sec:pgf} when they converge slowly or diverge. In the {NPSP}
case, $k_0=0$ and $\kk=\mathbf{0}$, \cref{eq:sum} is defined for a neutral cell, with the
{LGF} \cref{eq:lgf} in place of the PGF.
\par\endgroup

{\emph{Algorithmic overview.} We project the sources onto a uniform grid,
convolve with the complete kernel \cref{eq:complete}, and interpolate back
before correcting nearby interactions. By \cref{eq:quasi}, multiplying the
kernel by $e^{j\kk\cdot\rr}$ cancels its phase change across each periodic
face. Grid offsets then wrap modulo one period, so the FFT needs no zero
padding in those directions. The source and observer grids coincide, so
the convolution samples axes, planes, and zero offset, where it requires
the finite self term $\Qp$. Errors in these entries propagate through the
convolution even after local correction.}

\section{{Computation of the periodic Green's function}}
\label{sec:pgf}
{The method of \cref{sec:nonuniform,sec:grid} requires the complete PGF \cref{eq:complete}
only at the offsets between the nodes of a uniform grid, never between the
non-uniform points. Because the source and observer nodes coincide, these offsets include the
zero offset and offsets along the coordinate axes and in the coordinate planes, {where individual terms of some representations are singular.} This section recalls the representations used at
the regular offsets and then} gives the formulas {for} all singular PGF and LGF
kernel-table entries. A prime on a lattice sum omits the zero multi-index.

\subsection{{Nonsingular representations}}
\label{sec:nonsingular}
The series in \cref{eq:pgf} may converge slowly or diverge, depending on the wave numbers. A more
efficient nonsingular representation is the Floquet
expansion~\cite{jordan1986,oroskar2006,linton2010}
\begin{subequations}%
\label{eq:floquet}%
\begin{align}
G^p_{1D}(\rr) &= \sum_{m=-\infty}^{\infty} \frac{1}{4jL_x}\, e^{-jk_{xm}x}\,
   H_0^{(2)}\!\Bigl(k_{\rho m}\sqrt{y^2+z^2}\Bigr), \label{eq:floquet1}\displaybreak[0]\\
G^p_{2D}(\rr) &= \sum_{m,n=-\infty}^{\infty}
   \frac{e^{-jk_{xm}x-jk_{yn}y-jk_{zmn}|z|}}{2jk_{zmn}L_xL_y}, \label{eq:floquet2}\displaybreak[0]\\
G^p_{3D}(\rr) &= {G^p_{2D}(\rr)+\Delta G^p_{2D,3D}(\rr),} \label{eq:floquet3}\\
\Delta G^p_{2D,3D}(\rr) &= \sum_{m,n=-\infty}^{\infty} \frac{e^{-jk_{xm}x-jk_{yn}y}}{2jk_{zmn}L_xL_y}
   \biggl[ \frac{e^{-j(k_{zmn}-k_{z0})L_z}\, e^{-jk_{zmn}z}}{1-e^{-j(k_{zmn}-k_{z0})L_z}} \notag\\
 &\hspace{11em} + \frac{e^{-j(k_{zmn}+k_{z0})L_z}\, e^{jk_{zmn}z}}{1-e^{-j(k_{zmn}+k_{z0})L_z}}
   \biggr], \label{eq:dG}
\end{align}
\end{subequations}
where $H_0^{(2)}$ is the zeroth-order Hankel function of the second kind,
$k_{xm} = k_{x0}+2\pi m/L_x$, $k_{yn} = k_{y0}+2\pi n/L_y$,
$k_{\rho m} = (k_0^2-k_{xm}^2)^{1/2}$, and $k_{zmn} = (k_0^2-k_{xm}^2-k_{yn}^2)^{1/2}$. The square
roots have non-positive imaginary parts{ and are nonnegative when real.
For three-dimensional periodicity we reduce $z$ to $|z|\le L_z/2$ using \cref{eq:quasi}.
Coordinate permutations below also permute the Bloch components.} Away from Wood anomalies,
\cref{eq:floquet1} converges exponentially when $\sqrt{y^2+z^2}>0$, while \cref{eq:floquet2} and
the written form of \cref{eq:floquet3} {do so} when $|z|>0${; the term
$\Delta G^p_{2D,3D}$ converges exponentially even at $z=0$, away from the zeros of its
denominators}. {At $z=0$ the
two- and three-dimensional PGFs} can be evaluated by an Ewald form or by permuting
the transverse coordinate in the three-dimensional representation (\cref{eq:perm}).
Singular representation terms therefore arise on axis, $\sqrt{y^2+z^2}=0$, on the plane $z=0$ in
the two- and three-dimensional written forms, at self-potential points, $\sqrt{x^2+y^2+z^2}=0$,
and in the zero-wave-number limit.

For the latter case, $k_0=k_{x0}=k_{y0}=k_{z0}=0$, referred to as the no-phase static periodic
(NPSP) case, the PGF computed from \cref{eq:pgf} or \cref{eq:floquet} diverges{, and so does
the} potential in the unit cell for a general source distribution. However, finite PGF and
potential values are obtained for a neutral unit cell{, $\sum_{l=1}^{N} q_l = 0$.}
{This} neutral-cell condition is also required {in static Coulombic periodic
systems} to avoid a divergent zero-wave-number contribution in lattice
sums~\cite{deleeuw1980}{, and it} holds in many practical problems, for example {for}
the magnetic scalar potential of magnetized objects or the electrostatic
potential {of} polarized objects. {Then the PGF is}~\cite{marshall2000,ai2024fftpim}
\begin{subequations}%
\label{eq:lgf}%
\begin{align}
G^p_{1D}(\rr) ={}& -\frac{1}{2\pi L_x}\ln\Bigl(\sqrt{y^2+z^2}\Bigr)
   + \frac{1}{\pi L_x}\sum_{m=1}^{\infty}
   K_0\!\Bigl(\frac{2m\pi}{L_x}\sqrt{y^2+z^2}\Bigr)\cos\Bigl(\frac{2m\pi x}{L_x}\Bigr),
   \label{eq:lgf1}\displaybreak[0]\\
G^p_{2D}(\rr) ={}& -\frac{|z|}{2L_xL_y}
   - \frac{1}{4\pi L_x}\ln\Bigl(1-2e^{-2\pi|z|/L_y}\cos\Bigl(\frac{2\pi y}{L_y}\Bigr)
   + e^{-4\pi|z|/L_y}\Bigr) \notag\\
 & + \frac{1}{\pi L_x}\sum_{m=1}^{\infty}\sum_{n=-\infty}^{\infty}
   K_0\!\Bigl(\frac{2m\pi}{L_x}\sqrt{(nL_y+y)^2+z^2}\Bigr)\cos\Bigl(\frac{2m\pi x}{L_x}\Bigr),
   \label{eq:lgf2}\displaybreak[0]\\
G^p_{3D}(\rr) ={}& \frac{z^2-|z|L_z+L_z^2/6}{2L_xL_yL_z} \notag\\
 & - \frac{1}{4\pi L_x}\sum_{k=-\infty}^{\infty}
   \ln\Bigl(1-2e^{-2\pi|kL_z+z|/L_y}\cos\bigl(\tfrac{2\pi y}{L_y}\bigr)
   + e^{-4\pi|kL_z+z|/L_y}\Bigr) \notag\\
 & + \frac{1}{\pi L_x}\sum_{m=1}^{\infty}\sum_{n,k=-\infty}^{\infty}
   K_0\!\Bigl(\tfrac{2m\pi}{L_x}\sqrt{(nL_y+y)^2+(kL_z+z)^2}\Bigr)
   \cos\bigl(\tfrac{2m\pi x}{L_x}\bigr), \label{eq:lgf3}
\end{align}
\end{subequations}
where $K_0$ is the zeroth-order modified Bessel function of the second kind. The expressions
\cref{eq:lgf} are the lattice Green's functions (LGFs){; they} converge
exponentially away from their singular axes or planes. For a target error $\varepsilon$, the
number of terms of \cref{eq:floquet1} and \cref{eq:lgf1} scales as
$L_x\log(\varepsilon^{-1})/(y^2+z^2)^{1/2}$ for the one-dimensional case and as
$L_xL_y\log^2(\varepsilon^{-1})/z^2$ for the two- and three-dimensional spectral cases when
$|z|>0$.

Together, \cref{eq:floquet} and \cref{eq:lgf} permit PGF/LGF evaluation away from singular
representation points and Wood anomalies. A complete convolution table additionally requires
{the on-axis, on-plane, and self-potential entries listed above.}
The remainder of {this section} supplies formulas for these entries that
converge exponentially at the singular point itself, so no nearby-offset extrapolation is
needed to populate the table.

\subsection{Wave-propagating PGF entries}
\label{sec:pgf_wave}
Let $a_\pm = \exp[-j(k_0\pm k_{x0})L_x]$. For the one-dimensional self-potential entry of
\cref{eq:floquet1},
\begin{equation}
\label{eq:Q1D}
Q^p_{1D} = -\frac{1}{4\pi L_x}\bigl[\log(1-a_+)+\log(1-a_-)\bigr],
\end{equation}
valid away from the Wood anomalies $a_\pm=1$. For $0<x<L_x$, the on-axis entry is
\begin{equation}
\label{eq:lerch}
G^p_{1D}(x,0,0) = \frac{e^{jk_0x}a_+\Phi(a_+,1,1-x/L_x)+e^{-jk_0x}\Phi(a_-,1,x/L_x)}{4\pi L_x},
\end{equation}
where $\Phi$ is the Lerch transcendent. To derive \cref{eq:Q1D,eq:lerch},
first take $\operatorname{Im}k_0<0$ and real Bloch components.
At the origin, the two half-lattices give $\sum_{n\ge1}a_\pm^n/n=-\log(1-a_\pm)$
after multiplication by $4\pi L_x$. For $u=x/L_x\in(0,1)$, split the
image index into $i_x=n+1$ and $i_x=-n$, $n\ge0$. The two distances are
$L_x(n+1-u)$ and $L_x(n+u)$, so summing the resulting powers by
$\Phi(a,1,v)=\sum_{n\ge0}a^n/(n+v)$ gives \cref{eq:lerch}.
Continuation from the lossy case fixes the branches away from anomalies. One-dimensional on-axis polylogarithm formulas
for self and rational intra-period offsets were given in~\cite{mazor2017}; the Lerch form
removes {this} restriction. Numerical evaluation
{is} discussed in~\cite{aksenov2003}. At $x=L_x/2$,
\begin{equation}
\label{eq:lerchhalf}
\Phi(\upsilon,1,\tfrac12) = \frac{1}{\sqrt{\upsilon}}\log\frac{1+\sqrt{\upsilon}}{1-\sqrt{\upsilon}},
\end{equation}
obtained by summing the odd powers in the series for $\operatorname{arctanh}\sqrt{\upsilon}$.

For two-dimensional PGF entries on the plane $z=0$, the spectral form \cref{eq:floquet2} is
replaced by the Ewald form~\cite{jordan1986,oroskar2006}. With positive splitting parameter $E$
and {$R_{MN} = [(ML_x+x)^2+(NL_y+y)^2+z^2]^{1/2}$,}
\begin{subequations}%
\label{eq:ewald2d}%
\begin{align}
G^{p,sp}_{2D}(\rr) ={}& \sum_{M,N}\frac{e^{jk_{x0}ML_x+jk_{y0}NL_y}}{8\pi R_{MN}}
  \biggl[e^{-jk_0R_{MN}}\erfc\Bigl(R_{MN}E-\frac{jk_0}{2E}\Bigr) \notag\\
 & \hspace{9.5em} + e^{jk_0R_{MN}}\erfc\Bigl(R_{MN}E+\frac{jk_0}{2E}\Bigr)\biggr],
  \label{eq:ewald2d_sp}\displaybreak[0]\\
G^{p,spec}_{2D}(\rr) ={}& \sum_{m,n}\frac{e^{-jk_{xm}x-jk_{yn}y}}{4jk_{zmn}L_xL_y}
  \biggl[e^{-jk_{zmn}|z|}\erfc\Bigl(\frac{jk_{zmn}}{2E}-|z|E\Bigr) \notag\\
 & \hspace{9.5em} + e^{jk_{zmn}|z|}\erfc\Bigl(\frac{jk_{zmn}}{2E}+|z|E\Bigr)\biggr].
  \label{eq:ewald2d_spec}
\end{align}
\end{subequations}
The self-potential finite part is
\begin{align}
Q^p_{2D} &= G^{p,sp}_{2D}(\mathbf{0})\big|_{|M|+|N|>0} + G^{p,spec}_{2D}(\mathbf{0}) + C_E(k_0),
\label{eq:Q2D}\\
C_E(k_0) &= \frac{4jk_0-2jk_0\erfc\bigl(-\frac{jk_0}{2E}\bigr)
  -\frac{4E}{\sqrt{\pi}}\exp\bigl(\frac{k_0^2}{4E^2}\bigr)}{8\pi},
\label{eq:CE}
\end{align}
{where} $C_E$ is the classical finite part left after subtracting the free-space singularity
from the $M=N=0$ spatial Ewald term. Indeed, let $F(R)$ denote the
bracket in \cref{eq:ewald2d_sp}. Since $F(0)=2$, subtracting
$e^{-jk_0R}/(4\pi R)$ and taking $R\to0$ gives
$8\pi C_E=F'(0)+2jk_0$. Substitution of $\erfc(-w)=2-\erfc(w)$ and
$\erfc'(w)=-2e^{-w^2}/\sqrt\pi$ yields \cref{eq:CE}.

{By \cref{eq:floquet3}, the two- and three-dimensional PGFs differ by the term
$\Delta G^p_{2D,3D}$ of \cref{eq:dG}, which converges exponentially even at $z=0$.} Thus
\begin{subequations}%
\label{eq:perm}%
\begin{align}
G^p_{3D}(x,y,0|L_x,L_y,L_z) &= G^p_{3D}(0,x,y|L_z,L_x,L_y), \label{eq:perm_a}\\
G^p_{3D}(x,0,0|L_x,L_y,L_z) &= G^p_{3D}(0,0,x|L_y,L_z,L_x), \label{eq:perm_b}\\
G^p_{2D}(\rr)\big|_{z=0} &= G^p_{3D}(\rr)\big|_{z=0}-\Delta G^p_{2D,3D}(\rr)\big|_{z=0},
  \label{eq:perm_c}
\end{align}
\end{subequations}
and subtracting $G_0$ from both PGFs in \cref{eq:floquet3} before taking the limit gives
\begin{equation}
\label{eq:Q3D}
Q^p_{3D} = Q^p_{2D}+\Delta G^p_{2D,3D}(\mathbf{0}).
\end{equation}

\subsection{NPSP LGF entries}
\label{sec:pgf_npsp}
For the NPSP self-potential in three dimensions, define
$\rho_{MNK} = [(ML_x)^2+(NL_y)^2+(KL_z)^2]^{1/2}$,
$\kappa_{mnk} = (2m\pi/L_x)^2+(2n\pi/L_y)^2+(2k\pi/L_z)^2$, and choose $\beta>0$. Then
\begin{equation}
\label{eq:Q3Dnpsp}
Q^p_{3D} = -\frac{1}{4\pi\sqrt{\pi\beta}} - \frac{\beta}{L_xL_yL_z}
 + \frac{1}{4\pi}\sum_{M,N,K}{}^{\!\!\prime}\,\frac{\erfc({\tfrac{\rho_{MNK}}{2\sqrt{\beta}}})}{\rho_{MNK}}
 + \frac{1}{L_xL_yL_z}\sum_{m,n,k}{}^{\!\!\prime}\,\frac{e^{-\beta\kappa_{mnk}}}{\kappa_{mnk}} .
\end{equation}
Let $V=L_xL_yL_z$. Periodize the heat kernel
$(4\pi t)^{-3/2}\exp(-|\rr|^2/(4t))$ over the lattice.
Integrating the periodized kernel minus $1/V$ over $t>0$ gives the
zero-mean LGF, since each nonzero Fourier mode integrates to
$1/(V\kappa_{mnk})$. Splitting at $\beta$ and integrating the Fourier
series on $[\beta,\infty)$ yields the last sum. On $(0,\beta)$ each
image at distance $r$ contributes $\erfc(r/(2\sqrt\beta))/(4\pi r)$,
and the constant contributes $-\beta/V$. Subtracting $1/(4\pi r)$
from the direct term and letting $r\to0$ gives the first term of
\cref{eq:Q3Dnpsp}.

To extract lower-dimensional self terms, write
\begin{equation}
\label{eq:Q3Dconv}
\begin{aligned}
Q^p_{3D}\big|^{conv} ={}& \frac{L_z}{12L_xL_y}
 - \frac{1}{4\pi L_x}\sum_{k\neq0}\ln\bigl(1-2e^{-2\pi|kL_z|/L_y}+e^{-4\pi|kL_z|/L_y}\bigr)\\
 & + \frac{1}{\pi L_x}\sum_{m=1}^{\infty}\sum_{n,k}{}^{\!\prime}\,
   K_0\!\Bigl(\frac{2m\pi}{L_x}\sqrt{(nL_y)^2+(kL_z)^2}\Bigr)
 - \frac{1}{4\pi L_x}\ln(4\pi^2/L_y^2),
\end{aligned}
\end{equation}
and set $Q^p_{3D}|^{div} = Q^p_{3D}-Q^p_{3D}|^{conv}$, which is independent of $L_y$ and $L_z$.
To see this independence, take $\rr=(0,t,0)$ with $t\downarrow0$
in \cref{eq:lgf3} and subtract $1/(4\pi t)$. The $k=0$ logarithm has
argument $(2\pi t/L_y)^2+\bo(t^4)$. Its $\log t$ contribution and the
$(n,k)=(0,0)$ Bessel sum together give $G^p_{1D}(0,t,0)$ by \cref{eq:lgf1}.
The remaining sums converge uniformly for $0<t<\min(L_y,L_z)/2$,
since the nonzero transverse distances are at least half their values at
zero and the resulting exponential majorants are summable.
Their limits and the constant terms give \cref{eq:Q3Dconv}.
Thus $Q^p_{3D}|^{div}$ is the finite 1D self term.
The same separation of the $n=0$ term in \cref{eq:lgf2} gives
\begin{equation}
\label{eq:Q2Dnpsp}
Q^p_{2D} = \frac{1}{\pi L_x}\sum_{m=1}^{\infty}\sum_{n\neq0}
  K_0\!\Bigl(\frac{2m\pi|n|L_y}{L_x}\Bigr) - \frac{1}{4\pi L_x}\ln(4\pi^2/L_y^2)
  + Q^p_{3D}\big|^{div}.
\end{equation}
The auxiliary length $L_z$ is a free numerical parameter; choices such as $L_z=(L_x+L_y)/2$ or
$L_z=\sqrt{L_xL_y}$ balance real-space and reciprocal-space convergence.

Starting from Marshall's $K_0$ representation~\cite{marshall2000}, the two-dimensional on-axis
NPSP entry follows by exchanging periodic axes,
\begin{equation}
\label{eq:swap}
G^p_{2D}(x,0,0|L_x,L_y) = G^p_{2D}(0,x,0|L_y,L_x),
\end{equation}
where pairing the images indexed by $n$ and $-n-1$ gives
\begin{equation}
\label{eq:paired}
\begin{aligned}
G^p_{2D}(x,0,0|L_x,L_y) ={}& -\frac{1}{4\pi L_y}\ln\Bigl[2-2\cos\Bigl(\frac{2\pi x}{L_x}\Bigr)\Bigr]\\
 & + \frac{1}{\pi L_y}\sum_{m=1}^{\infty}\sum_{n=0}^{\infty}
   \Bigl[K_0\!\Bigl(\frac{2m\pi d_n^-}{L_y}\Bigr)+K_0\!\Bigl(\frac{2m\pi d_n^+}{L_y}\Bigr)\Bigr],\\
 & d_n^- = nL_x+x, \qquad d_n^+ = (n+1)L_x-x, \qquad 0<x<L_x .
\end{aligned}
\end{equation}
In one dimension, subtract the self-image sum termwise from the
on-axis sum. The additive constant cancels. For $u=x/L_x$ this gives
\[
4\pi L_x(G^p_{1D}(x,0,0)-Q^p_{1D})
=\frac1u+\sum_{n=1}^\infty\left(\frac1{n+u}+\frac1{n-u}-\frac2n\right).
\]
Both differences from $1/n$ are summable. Applying
$\psi(v)+\gamma=\sum_{n\ge0}[(n+1)^{-1}-(n+v)^{-1}]$~\cite{dlmf}
at $v=u,1-u$ yields
\begin{equation}
\label{eq:digamma}
G^p_{1D}(x,0,0) = Q^p_{1D} - \frac{\psi(x/L_x)+\psi(1-x/L_x)+2\gamma}{4\pi L_x},
\qquad 0<x<L_x,
\end{equation}
where $\psi$ is the digamma function and $\gamma$ is the Euler--Mascheroni constant. The
one-dimensional self-potential is
\begin{equation}
\label{eq:Q1Dnpsp}
Q^p_{1D} = Q^p_{3D}\big|^{div}_{L_x},
\end{equation}
computed conveniently with auxiliary lengths $L_y=L_z=L_x$.

\subsection{A priori truncation bounds for singular entries}
\label{sec:pgf_trunc}
{
Fix $0<\varepsilon<1$ and an offset $0<x<L_x$. In \cref{eq:paired} set
$a=2\pi\min(x,L_x-x)/L_y$ and $b=2\pi L_x/L_y$.
Since $K_0(t)=\int_0^\infty e^{-t\cosh u}\,du\le e^{-t}\sqrt{\pi/(2t)}$
for $t>0$, each pair is bounded by $C e^{-am-bn}$.
Outside $1\le m\le M$, $0\le n\le N$, either $m>M$ or $n>N$.
Summing each strip over the full complementary index gives
\begin{equation}
\label{eq:tailK}
|R_{M,N}|\le C\bigl(e^{-aM}+e^{-bN}\bigr).
\end{equation}
Here and below $C$ may change between bounds. It is independent of the cutoffs
but may depend on the offset. Thus choosing
}
\begin{equation}
\label{eq:truncK}
M_\varepsilon = \left\lceil\frac{L_y\log(1/\varepsilon)}{2\pi\min(x,L_x-x)}\right\rceil,
\qquad
N_\varepsilon = \left\lceil\frac{L_y\log(1/\varepsilon)}{2\pi L_x}\right\rceil
\end{equation}
{
gives an $\bo(\varepsilon)$ tail for fixed $x$. The estimate is nonuniform near the endpoints.
For \cref{eq:ewald2d} at $z=0$, reduce the spatial offsets modulo the periods
(with the corresponding Bloch factors) and reindex the real Bloch components so that
$|x_\iota|\le L_\iota/2$ and $|k_{\iota0}|\le\pi/L_\iota$ for $\iota=x,y$.
Let $M_\iota$ and $P_\iota$ denote symmetric spatial and spectral cutoffs.
The two rectangular tails satisfy
\begin{equation}
\label{eq:tailE}
|R_{\rm sp}|\le C\sum_{\iota=x,y}e^{-(EL_\iota M_\iota)^2},
\qquad
|R_{\rm spec}|\le C\sum_{\iota=x,y}e^{-(\pi P_\iota/(EL_\iota))^2}.
\end{equation}
The half-period shifts are absorbed by the first omitted index
(see the proof of \cref{prop:trunc}). With $E=\sqrt{\pi/(L_xL_y)}$~\cite{jordan1986},
the following $x$ cutoffs suffice for an $\bo(\varepsilon)$ tail,
}
\begin{equation}
\label{eq:truncE}
M^{spatial}_\varepsilon = \left\lceil\frac{\sqrt{\log(1/\varepsilon)}}{L_xE}\right\rceil,
\qquad
M^{spectral}_\varepsilon = \left\lceil\frac{EL_x}{\pi}\sqrt{\log(1/\varepsilon)}\right\rceil,
\end{equation}
{where $M_x=M^{spatial}_\varepsilon$ and $P_x=M^{spectral}_\varepsilon$.
Replace $L_x$ by $L_y$ for the other axis. The same argument applies to
\cref{eq:Q3Dnpsp}. These asymptotic bounds do not certify a common finite cutoff
for all grid offsets. See \cref{sec:err_formula} for the work per entry.}
\subsection{Complete kernel-table assembly}
\label{sec:pgf_table}
{The table for a uniform Cartesian grid} is filled as follows.
Nonsingular entries use \cref{eq:floquet} or \cref{eq:lgf}; on-plane PGF entries use the Ewald
form \cref{eq:ewald2d} or coordinate exchange; and on-axis and self-potential entries use
\cref{eq:Q1D}--\cref{eq:Q1Dnpsp}. Reusable constants such as $Q^p_{1D}$, $Q^p_{2D}$, $Q^p_{3D}$,
$Q^p_{3D}|^{div}$, and Ewald auxiliary sums are cached only for a fixed set of periods, wave
numbers, branch choices, Ewald parameters, and truncation ranges. {The table holds
the complete PGF \cref{eq:complete} at the grid offsets{, with} $\Qp$ {at zero offset}.}

\section{{Superposition for non-uniform points with the complete PGF}}
\label{sec:nonuniform}
\begingroup\ignorespaces
This section evaluates the sum \cref{eq:sum} for the non-uniform points. The procedure follows
the FFT-based near-zone evaluation of~\cite{ai2024fftpim}, which builds on the adaptive
integral and precorrected-FFT methods~\cite{bleszynski1996,phillips1997}: the sources
are projected onto a uniform grid, the grid-to-grid interactions are computed by FFT, the grid
potential is interpolated to the observers, and the inaccurate near interactions are corrected.
The difference from~\cite{ai2024fftpim} is the kernel of the grid-to-grid step{: instead of
the near-cell part of the PGF, supplemented by a separate far-zone interpolation, the grid
carries the complete PGF computed} by the formulas of \cref{sec:pgf}, so one uniform grid and one
table carry all images and no near and far cells are needed. The singularity extraction is still
required and is done without touching the PGF.
\par\endgroup

\subsection{{Auxiliary uniform grid and interpolation}}
\label{sec:nu_grid}
\begingroup\ignorespaces
We introduce an auxiliary uniform Cartesian grid with nodes
$\rr_g = (g_x\Delta_x, g_y\Delta_y, g_z\Delta_z)$, where $g=(g_x,g_y,g_z)$ is an integer
multi-index and $\Delta_x$, $\Delta_y$, $\Delta_z$ are the grid spacings. In every periodic
direction $\iota$ the grid spans exactly one period, {$N_\iota\Delta_\iota = L_\iota$,}
so that the node $\rr_g+\LL_{\ii}$ is again a node of the grid. In a nonperiodic direction the
grid covers the point set and the margin of the interpolation stencils. The nodes
with $0\le g_\iota\le N_\iota-1$ form the set $\Gamma$ of the $N_g=N_xN_yN_z$ nodes of the zeroth
cell; {for the complexity estimate we assume} $N_g=\bo(N)$. Every node
has a unique decomposition
\begin{equation}
\label{eq:reduce}
\rr_g = \rr_{\bar g} + \LL_{\mathbf{s}(g)}, \qquad \bar g\in\Gamma,
\end{equation}
{where} $\bar g$ {reduces} the indices of $g$ modulo $N_\iota$ in the periodic
directions and $\LL_{\mathbf{s}(g)}$ is the lattice vector; $\mathbf{s}(g)=\mathbf{0}$
for $g\in\Gamma$. The source and observer grids coincide{, which is why} the complete
PGF {with} its singular entries is {needed} at the grid offsets.

Each point $\rr_n$ is assigned a stencil $S_n$ of $(\ord+1)^3$ grid nodes, the tensor product of the
$\ord+1$ consecutive nodes per direction centered on the point, and the weights
$w_{n,g}$, $g\in S_n$, of Lagrange interpolation of order $\ord$, so that
$f(\rr_n)\approx\sum_{g\in S_n}w_{n,g}f(\rr_g)$ for smooth $f$ and
$\sum_{g\in S_n}w_{n,g}=1$. The stencil is formed from the geometric positions of the nodes. For
a point within $(\ord+1)\Delta_\iota/2$ of a periodic face it can therefore contain nodes
outside the zeroth cell, $g\notin\Gamma$, with $\mathbf{s}(g)\neq\mathbf{0}$
(\cref{fig:schematic}, right).
\par\endgroup

\subsection{{Projection, grid-to-grid superposition, and interpolation}}
\label{sec:nu_steps}
\begingroup\ignorespaces
{If $\bar{G}^{p}$ is smooth over the stencils of two points, interpolating} in both arguments gives
\begin{equation}
\label{eq:twosided}
\bar{G}^{p}(\rr_m-\rr_n) \approx \sum_{a\in S_m}\sum_{b\in S_n}
  w_{m,a}\,\bar{G}^{p}(\rr_a-\rr_b)\,w_{n,b} .
\end{equation}
By \cref{eq:quasi,eq:reduce}, {a} kernel between stencil nodes reduces to {one in}
the zeroth cell,
\begin{equation}
\label{eq:fold}
\bar{G}^{p}(\rr_a-\rr_b)
  = e^{-j\kk\cdot\LL_{\mathbf{s}(a)}}\;\bar{G}^{p}(\rr_{\bar a}-\rr_{\bar b})\;
    e^{j\kk\cdot\LL_{\mathbf{s}(b)}} .
\end{equation}
Using \cref{eq:twosided,eq:fold} in \cref{eq:sumT} for all pairs and {reordering} the sums {gives}
three steps.

\emph{Step 1: projection of the sources onto the grid.} The grid sources are
\begin{equation}
\label{eq:project}
q^{g}_{b} = \sum_{n=1}^{N}\;\sum_{\substack{g\in S_n\\ \bar g=b}}
  w_{n,g}\,e^{j\kk\cdot\LL_{\mathbf{s}(g)}}\,q_n , \qquad b\in\Gamma .
\end{equation}
A weight on a node outside the cell is folded onto the equivalent node of the cell
and multiplied by the Bloch factor of {its} lattice vector.

\emph{Step 2: periodic grid-to-grid superposition.} The grid potential is
\begin{equation}
\label{eq:gridsum}
u^{g}_{a} = \sum_{b\in\Gamma}\bar{G}^{p}(\rr_a-\rr_b)\,q^{g}_{b} , \qquad a\in\Gamma .
\end{equation}
This is a superposition sum between coinciding uniform source and observer grids. Its kernel is
the complete PGF at the grid offsets, that is, the table of \cref{sec:pgf_table}; the term $b=a$
uses the self-potential $\Qp$. {Its FFT evaluation} is the subject of
\cref{sec:grid}.

\emph{Step 3: interpolation to the observers.} The potential at the points is
\begin{equation}
\label{eq:interp}
u^{\mathrm{grid}}(\rr_m) = \sum_{g\in S_m} w_{m,g}\,e^{-j\kk\cdot\LL_{\mathbf{s}(g)}}\,
  u^{g}_{\bar g} , \qquad m\in[1,N] .
\end{equation}

Steps 1 and 3 cost $\bo(N)$ operations and use the same sparse matrix of weights, and step 2
costs $\bo(N_g\log N_g)$. Together, the three steps compute
\begin{equation}
\label{eq:Ggrid}
u^{\mathrm{grid}}(\rr_m) = \sum_{n=1}^{N} G^{\mathrm{grid}}(\rr_m,\rr_n)\,q_n ,
\qquad
G^{\mathrm{grid}}(\rr_m,\rr_n) = \sum_{a\in S_m}\sum_{b\in S_n}
  w_{m,a}\,\bar{G}^{p}(\rr_a-\rr_b)\,w_{n,b} ,
\end{equation}
for all pairs, including $n=m$. In the NPSP case the weights of each point sum to one and
$\kk=\mathbf{0}$, so $\sum_{b}q^{g}_{b}=\sum_{n}q_n=0$: the projection preserves the neutrality
condition {of \cref{sec:nonsingular}}, which the LGF requires on the grid.
\par\endgroup

\subsection{{Singularity extraction with near images}}
\label{sec:nu_corr}
\begingroup\ignorespaces
The approximation \cref{eq:twosided} is accurate only where $\bar{G}^{p}$ is smooth over the two
stencils. By \cref{eq:complete}, $\bar{G}^{p}(\rr)$ is the sum of the free-space terms
$e^{-j\kk\cdot\LL_{\ii}}\,\Ghat(\rr-\LL_{\ii})$, and the term $\ii$ is singular at
$\rr=\LL_{\ii}$. For an observer $\rr_m$, the rapidly varying part of
$\bar{G}^{p}(\rr_m-\rr_n)$ is therefore the free-space contribution of those images
$\rr_n+\LL_{\ii}$ of the source that lie close to $\rr_m$; {the direct term is included when $|\rr_m-\rr_n|\le\DER$.
Accuracy for the remaining terms requires separation of both stencils
as specified in \cref{sec:err_nu}.} It is
thus sufficient to correct the free-space contributions of the near images. Let
\begin{equation}
\label{eq:nearset}
\OER(m) = \bigl\{(n,\ii) : |\rr_m-\rr_n-\LL_{\ii}| \le \DER\bigr\}
\end{equation}
be the set of source images in the error-correction region of radius $\DER$ around the observer,
where $\DER$ is a few grid spacings (\cref{fig:schematic}, right). The set contains the observer
itself, $(n,\ii)=(m,\mathbf{0})$. {With the exact grid table $g$, the corrected approximation is}
\begin{gather}
\label{eq:correct}
{U_m(g)} = u^{\mathrm{grid}}(\rr_m)
 + \sum_{(n,\ii)\in\OER(m)} e^{-j\kk\cdot\LL_{\ii}}
   \Bigl[\Ghat(\rr_m-\rr_n-\LL_{\ii})\!-\!G_0^{\mathrm{grid}}(\rr_m,\rr_n+\LL_{\ii})\Bigr] q_n ,\\
\label{eq:G0grid}
G_0^{\mathrm{grid}}(\rr_m,\rr_n+\LL_{\ii}) = \sum_{a\in S_m}\sum_{b\in S_n}
  w_{m,a}\,\Ghat(\rr_a-\rr_b-\LL_{\ii})\,w_{n,b} .
\end{gather}
The quantity \cref{eq:G0grid} is the free-space interaction between the observer and image $\ii$
of source $n$ exactly as steps 1--3 computed it, since by \cref{eq:complete,eq:Ggrid}
$G^{\mathrm{grid}}(\rr_m,\rr_n)=\sum_{\ii}e^{-j\kk\cdot\LL_{\ii}}\,
G_0^{\mathrm{grid}}(\rr_m,\rr_n+\LL_{\ii})$. The correction \cref{eq:correct}{, which is step~4 of the procedure,} removes this
grid-mediated term for the near images and adds the exact one.

\emph{The PGF is not modified.} The correction contains only the free-space Green's function.
The PGF table of step 2 is used as computed in \cref{sec:pgf}, and the PGF is never evaluated at
the non-uniform offsets $\rr_m-\rr_n$. In~\cite{ai2024fftpim}, by comparison, the correction is
written in terms of the near-zone part of the PGF.

\emph{Phase factors.} Each near image enters \cref{eq:correct} with the factor
$e^{-j\kk\cdot\LL_{\ii}}$ with which it enters the PGF \cref{eq:pgf}, and the
factor multiplies both the exact and the grid-mediated term. Without it, the subtracted term
would not cancel the contribution that steps 1--3 computed with the PGF table. The factor equals
one for the direct term and for all images when no phase shift is present.

\emph{Number of near images.} For an observer in the interior of the cell, only direct terms
appear. For an observer within $\DER$ of a periodic face, the sources next to the opposite face
contribute through the image that brings them next to the observer, as in~\cite{ai2024fftpim}.
In a box-based implementation, the neighbor boxes of a box adjacent to a periodic face are found
by periodic wrapping, and every wrapped box carries its lattice vector and phase factor. A
pair $(m,n)$ {contributes at most one term if $L_\iota>2\DER$
in every periodic direction, since distinct images are then more than $2\DER$
apart. Otherwise, include every image satisfying \cref{eq:nearset}, including
combinations of shifts across several faces.} {All} remaining images are at a distance larger than $\DER$ and are represented by
the PGF table.

\emph{Self term.} For $(n,\ii)=(m,\mathbf{0})$ the exact term vanishes, $\Ghat(\mathbf{0})=0$, and
\cref{eq:correct} subtracts the spurious free-space interaction of the stencil
of the point with itself. {When $\DER<\min_{\iota\ {\rm periodic}}L_\iota$, what remains of} the $n=m$ term of \cref{eq:Ggrid} is
\begin{equation}
\label{eq:selfterm}
\sum_{a\in S_m}\sum_{b\in S_m} w_{m,a}\,\bigl[\bar{G}^{p}-\Ghat\bigr](\rr_a-\rr_b)\,w_{m,b}\;q_m
\;\approx\; \Qp q_m ,
\end{equation}
the two-sided interpolation of the regular part $\Gp-G_0$ of the PGF, whose value at zero offset
is $\Qp$ by \cref{eq:Qp}. The procedure thus reproduces the self-potential term of
\cref{eq:sum}{, but} only if the zero-offset entry of the table is $\Qp$; the stencil nodes
are also aligned along the grid axes and planes, which brings in the on-axis and on-plane
entries. This is where the singular formulas of \cref{sec:pgf} enter the non-uniform sum, even
though no two points coincide.

\emph{Accuracy.} After the correction, the kernel that steps 1--3 must represent for the observer
$\rr_m$ is $\bar{G}^{p}$ without the free-space terms of the images in $\OER(m)$. {Under the separation and smoothness assumptions of \cref{sec:err_nu},
the relative interpolation error for an individual uncorrected image is
$\bo((\Delta/d)^{\ord+1})$ when $|k_0|d$ is bounded.} The accuracy is controlled by the order $\ord$ and the ratio $\DER/\Delta$,
as in nonperiodic FFT methods with local corrections~\cite{bleszynski1996,phillips1997}. The PGF
adds no further parameter; in particular, there is no counterpart of the number of near-zone
image layers of~\cite{ai2024fftpim}. For wave-propagating problems the grid must also resolve
the wavelength.

The bracket in \cref{eq:correct} {depends on the geometry, interpolation rule, and $k_0$.} It is computed once and stored as
a sparse $N\times N$ matrix with $\bo(N)$ entries {for fixed order, bounded box occupancy, and bounded $\DER/\Delta_\iota$},
so step 4 costs $\bo(N)$ operations per evaluation.
\par\endgroup

\subsection{{Summary and comparison with near- and far-cell splitting}}
\label{sec:nu_summary}
\begingroup\ignorespaces
The procedure consists of a preprocessing stage, executed once for given
points, periods, and wave numbers, and an evaluation stage, executed for every
source vector.
\begin{enumerate}
\item[] \emph{Preprocessing.}
\item[(a)] Compute the interpolation weights $w_{n,g}$ and the near sets $\OER(m)$.
\item[(b)] Fill the complete PGF table with the formulas of \cref{sec:pgf},
  apply the Bloch envelope of \cref{sec:grid_bloch} if a phase shift is present, and compute {its}
  FFT.
\item[(c)] Compute the sparse correction matrix, i.e., the brackets of \cref{eq:correct} summed
  over the near images with their phase factors.
\item[] \emph{Evaluation.}
\item[1.] Project the sources onto the grid, \cref{eq:project}.
\item[2.] Compute the grid-to-grid superposition \cref{eq:gridsum} by a cyclic FFT
  (\cref{sec:grid}).
\item[3.] Interpolate the grid potential to the observers, \cref{eq:interp}.
\item[4.] Add the product of the correction matrix with the sources, \cref{eq:correct}.
\end{enumerate}
{Under these conditions, a box search gives linear work for (a) and (c).
Step (b) requires $\bo(N_g)$ kernel evaluations and an $\bo(N_g\log N_g)$ FFT.
Subsequent evaluations cost $\bo(N+N_g\log N_g)$ operations.}
Compared with the near- and far-cell splitting of~\cite{ai2024fftpim}, the procedure uses a
single grid instead of separate near- and far-zone grids; its table entries are single
evaluations of the complete PGF instead of sums over $(2i_d+1)^d$ near-zone images for $i_d$
image layers in $d$ periodic directions; it has no far-zone projection, superposition, and
interpolation; and its accuracy does not depend on $i_d$. Moreover, the complete PGF is
quasi-periodic, whereas the truncated near-zone kernel is not{, which}
removes the zero padding and the table mirroring from the periodic directions of step 2
{(\cref{sec:grid})}. The
price is that the PGF {is needed} at the singular grid offsets, which \cref{sec:pgf}
provides.
\par\endgroup

\section{{Periodic grid-to-grid superposition}}
\label{sec:grid}
This section applies the complete table {of} \cref{sec:pgf} to {step 2 of
\cref{sec:nonuniform}, the periodic grid-to-grid superposition \cref{eq:gridsum}.} {Without a
phase shift the periodic directions require neither zero padding nor table mirroring{; with}
{one, the same holds after} Bloch-envelope phase compensation.}

\subsection{Periodic grid superposition}
\label{sec:grid_sum}
Consider {the} grid {of \cref{sec:nu_grid}} {with}
{$N_g$}${}= N_x\times N_y\times N_z$ points{, each with} coordinate $\rr_{i,j,k}$ and
source strength {$q_{i,j,k}$, the projected source \cref{eq:project} at that node}, where
$i\in[1,N_x]$, $j\in[1,N_y]$, and $k\in[1,N_z]$. {The grid spacings are $\Delta_x$,
$\Delta_y$, and $\Delta_z$, and the domain dimensions are $D_\iota=N_\iota\Delta_\iota$ for
$\iota\in\{x,y,z\}$.} {In} each periodic direction, $L_\iota\ge D_\iota$ {is required}.
{The grid of \cref{sec:nu_grid} {has} $D_\iota=L_\iota$,
the case of a periodic boundary condition on the unit cell. If the points occupy only a
part of the period, the nodes that carry sources span $D_\iota<L_\iota$, and $L_\iota$ is an
integer multiple of $\Delta_\iota$.} The potential at each grid point,
$u_{i,j,k}=u(\rr_{i,j,k})$, is the convolution between the grid source $q_{i,j,k}$ and the
Green's function kernel $G$:
\begin{subequations}%
\label{eq:conv}%
\begin{align}
u_{i,j,k} &= \sum_{\gamma=1}^{N_x}\sum_{\zeta=1}^{N_y}\sum_{\xi=1}^{N_z}
   G(\rr_{i,j,k}-\rr_{\gamma,\zeta,\xi})\,q_{\gamma,\zeta,\xi} \label{eq:conv_a}\\
 &= G(\rr_{i,j,k}-\rr_{\gamma,\zeta,\xi})\otimes q_{\gamma,\zeta,\xi}. \label{eq:conv_b}
\end{align}
\end{subequations}
{For the periodic problem, $G$ is the complete PGF $\Gc$ of \cref{eq:complete}, and
\cref{eq:conv_a} is the grid sum \cref{eq:gridsum}.} Direct evaluation of \cref{eq:conv_a} scales
as {$\bo(N_g^2)$}{, whereas the} convolution form \cref{eq:conv_b} {is} accelerated by FFT and
scales as {$\bo(N_g\log N_g)$}.

\subsection{{No phase shift: cyclic PGF table without mirroring}}
\label{sec:grid_cyclic}
A standard FFT convolution zero-pads the source, mirrors the kernel, applies FFTs, multiplies in
the Fourier domain, applies the inverse FFT, and truncates the
result~\cite{goodman1991,phillips1997,bleszynski1996,li2010pim}. {The index
difference $i-\gamma$ in \cref{eq:conv_a} takes the $2N_x-1$ values from $-(N_x-1)$ to $N_x-1$,
and similarly along $y$ and $z$. A nonperiodic kernel must be tabulated for all these offsets:
the table computed for the non-negative offsets is mirrored to the negative ones, and the source
is zero-padded to the same length so that the cyclic convolution of the FFT does not
wrap around.} For a three-dimensional grid, this embedding increases the kernel size from
$N_x\times N_y\times N_z$ to $(2N_x-1)\times(2N_y-1)\times(2N_z-1)${, which is nearly eight
times} the original {size}.

Periodic kernels remove this overhead. If the periodic boundary
condition holds in direction $\iota$ with $D_\iota=L_\iota$ and no phase shift is present, the
PGF is cyclic:
\begin{equation}
\label{eq:cyclic}
\Gp(\rr+L_\iota\hat{\iota}) = \Gp(\rr+D_\iota\hat{\iota}) = \Gp(\rr).
\end{equation}
{A negative index difference $i-\gamma<0$ then addresses the same kernel value as the
difference $i-\gamma+N_x\ge0$. The $N_x$ entries of one period already contain all $2N_x-1$
offsets, and the sum \cref{eq:conv_a} over the unit cell, which accounts for all images through
the PGF, is exactly a cyclic convolution of length $N_x$. For three periodic directions,
\begin{equation}
\label{eq:cyclicconv}
u_{i,j,k} = \sum_{\gamma=1}^{N_x}\sum_{\zeta=1}^{N_y}\sum_{\xi=1}^{N_z}
  \Gc_{(i-\gamma)\bmod N_x,\,(j-\zeta)\bmod N_y,\,(k-\xi)\bmod N_z}\; q_{\gamma,\zeta,\xi},
\end{equation}
where $\Gc_{i,j,k}=\Gc(i\Delta_x,j\Delta_y,k\Delta_z)$, with $0\le i\le N_x-1$,
$0\le j\le N_y-1$, and $0\le k\le N_z-1$, is the table over one period.} Therefore, the source
{need not} be zero-padded and the kernel {need not} be mirrored along that periodic
direction{, which is} {transformed with the length $N_\iota$ instead of $2N_\iota-1$.
The {table size, the FFT memory, and the operation count} of the
grid-to-grid step are therefore reduced by factors of about two, four, and eight for one, two,
and three periodic directions; the precise counts are given in
\cref{sec:err_cost}. Nonperiodic directions are zero-padded and mirrored as usual. The table over
one period contains the zero offset and the on-axis and on-plane offsets, which are supplied by
the singular formulas of \cref{sec:pgf}.}

\subsection{Bloch-envelope phase compensation}
\label{sec:grid_bloch}
A phase-shifted PGF is not cyclic{, and a direct FFT evaluation of
\cref{eq:conv_a} would return to the zero-padded source and to a table over all $2N_\iota-1$
offsets}. This {is} the standard quasi-periodic, or Floquet--Bloch, boundary
condition {of} periodic scattering and wave
problems~\cite{bloch1929,linton2010,barnett2011,zhang2018,bruno2014,bruno2019}.
{By \cref{eq:quasi}, a shift by the period $L_\tau$ along a periodic direction $\tau$ with
phase shift $k_{\tau0}$ multiplies the PGF by $e^{-jk_{\tau0}L_\tau}$.} We {turn} this
quasi-periodic kernel {into a cyclic one with} a phase factor over all phase-shifted
periodic directions $\iota'${, the Bloch envelope}
\begin{equation}
\label{eq:envelope}
\phi(\rr) = \prod_{\iota'} e^{jk_{\iota'0}\,\rr\cdot\hat{\iota'}} {{}= e^{j\kk\cdot\rr} .}
\end{equation}
The transformed source and kernel are
\begin{equation}
\label{eq:transformed}
q'_{i,j,k} = q_{i,j,k}\,\phi(\rr_{i,j,k}), \qquad G'(\rr) = \Gp(\rr)\,\phi(\rr).
\end{equation}
The transformed kernel is cyclic. For any phase-shifted periodic direction $\tau$,
\begin{equation}
\label{eq:Gprime}
G'(\rr+L_\tau\hat{\tau}) = \Gp(\rr)e^{-jk_{\tau0}L_\tau}\,\phi(\rr)e^{jk_{\tau0}L_\tau} = G'(\rr).
\end{equation}
The convolution {is therefore} performed with $G'$ without doubling the size along
phase-shifted directions. {Because
$\phi(\rr-\rr')\,\phi(\rr')=\phi(\rr)$, the} transformed potential {is}
\begin{equation}
\label{eq:uprime}
u'_{i,j,k} = \sum_{\gamma,\zeta,\xi} G'(\rr_{i,j,k}-\rr_{\gamma,\zeta,\xi})\,q'_{\gamma,\zeta,\xi}
 = \phi(\rr_{i,j,k})\,u_{i,j,k} ,
\end{equation}
{and the} physical potential is $u_{i,j,k}=u'_{i,j,k}/\phi(\rr_{i,j,k})$. The
phase compensation adds only {$\bo(N_g)$} element-wise operations, so the complexity
remains {$\bo(N_g\log N_g)$}. When $D_\iota=L_\iota$, the convolution size is reduced by
factors of up to two, four, and eight for \mbox{one-,} \mbox{two-,} and three-dimensional {periodicity}.
More generally, when $L_\iota<2D_\iota$, the source {is} padded only to $L_\iota$, giving a
size reduction of $\prod_\iota 2D_\iota/L_\iota$.

\begingroup\ignorespaces
The same steps apply to the complete PGF, $G'(\rr)=\Gc(\rr)\,\phi(\rr)$, whose zero-offset entry
remains $\Qp$ because $\phi(\mathbf{0})=1$. {The} envelope combines {simply} with the projection and
interpolation of \cref{sec:nu_steps}. Since $\phi(\rr_g)=\phi(\rr_{\bar g})\,
e^{j\kk\cdot\LL_{\mathbf{s}(g)}}$ by \cref{eq:reduce}, the Bloch factors of the folded stencil
nodes in \cref{eq:project,eq:interp} are absorbed into the envelope evaluated at the actual,
unfolded position of each stencil node:
\begin{equation}
\label{eq:envproj}
q'_{b} = \phi(\rr_b)\,q^{g}_{b}
 = \sum_{n=1}^{N}\;\sum_{\substack{g\in S_n\\ \bar g=b}} w_{n,g}\,\phi(\rr_g)\,q_n ,
\qquad
u^{\mathrm{grid}}(\rr_m) = \sum_{g\in S_m} w_{m,g}\,\frac{u'_{\bar g}}{\phi(\rr_g)} .
\end{equation}
The envelope is thus applied to every stencil weight at the position of its node, the folding
onto the cell and the grid-to-grid superposition are free of phase factors, and the envelope is
removed during the interpolation. The phase factors of the near images in \cref{eq:correct} are
not affected by the envelope.
\par\endgroup

\section{Error analysis and computational complexity}
\label{sec:error}
The tail estimates in \cref{sec:pgf_trunc} control {the} entrywise PGF/LGF error{. This
section propagates} those errors through the complete table and {the} final cyclic
convolution{, and then to the potential at the non-uniform points}{, and gives the work
and storage}.

\subsection{Formula-level convergence}
\label{sec:err_formula}
Let $g$ denote one singular PGF or LGF entry supplied by
\cref{sec:pgf_wave,sec:pgf_npsp}, and let $g_\varepsilon$ be the value obtained by truncating each convergent
series according to the target tolerance $\varepsilon$. Throughout this subsection the periods
are fixed and positive, {the offset is fixed, the Bloch vector is real,} the Ewald splitting parameters lie in a {compact subinterval of $(0,\infty)$}, and
the wave numbers remain in a compact admissible set separated from Wood-anomaly denominators by a
positive margin $\delta$. Special functions used through analytic continuation are evaluated to
the requested tolerance.

\begin{prop}[singular-entry truncation error]
\label{prop:trunc}
Under the admissibility assumptions above, every singular formula used in this paper has a
constant $C_g>0$, independent of $\varepsilon$ and of the truncation indices, such that in exact
arithmetic
\begin{equation}
\label{eq:truncerr}
|g-g_\varepsilon| \le C_g\,\varepsilon .
\end{equation}
The constant may depend on the periods, wave numbers, Ewald splitting parameters, branch choices,
{the offset,} and the separation margin $\delta$, but not on the requested tolerance.
\end{prop}
\begin{proof}
Each singular formula is a finite sum of closed-form terms and absolutely convergent lattice
sums. The logarithm and digamma contributions have no lattice truncation error. The Lerch term is
either reduced to the logarithmic form \cref{eq:lerchhalf}, evaluated by an absolutely convergent
power series with tail bounded by $|\upsilon|^{J+1}/[(J+1+\alpha)(1-|\upsilon|)]$ after index $J$ for $\Phi(\upsilon,1,\alpha)$ when $|\upsilon|<1$, or evaluated by analytic continuation
with absolute tolerance $\varepsilon$.

{
Choose $J$ so that this tail bound is at most $\varepsilon$ whenever the power series is used. For \cref{eq:paired}, summing the majorant in \cref{sec:pgf_trunc} over the two strips gives
\[
 |R_{M,N}|\le C\frac{e^{-a(M+1)}+e^{-a-b(N+1)}}{(1-e^{-a})(1-e^{-b})}.
\]
For \cref{eq:Q3Dconv}, put $r=|n|+|k|\ge1$.
The Bessel argument is at least $c m r$ with
$c=\sqrt{2}\pi\min(L_y,L_z)/L_x$. Since $2mr\ge m+r$,
a separable majorant is $C e^{-c(m+r)/2}$. For \cref{eq:Q2Dnpsp} take $r=|n|$ and $c=2\pi L_y/L_x$. The logarithmic terms in \cref{eq:Q3Dconv} decay as
$e^{-2\pi |k|L_z/L_y}$ by $-\log(1-t)\le t/(1-t)$ for $0<t<1$.
For \cref{eq:dG}, let $s=|m|+|n|$. For sufficiently large $s$,
$\operatorname{Re}(jk_{zmn})\ge c_1s$ for some $c_1>0$, by the square-root formula.
The denominators are then bounded away from zero, and each term is bounded by
$C e^{-c_1s(L_z-|z|)}$. For \cref{eq:floquet2} after permutation, the
corresponding distance is $|z|>0$. In each geometric bound with rate $\lambda$
per index, retain at least $\lceil\log(1/\varepsilon)/\lambda\rceil$ indices
in each applicable direction and include all exceptional low modes.
Summing over the union of omitted strips gives $\bo(\varepsilon)$.

For the spatial Ewald terms write $w=ER\pm jk_0/(2E)$ with $R=R_{MN}$.
For $\operatorname{Re}w>0$, integration along a horizontal ray gives
\[
 |\erfc(w)|\le \frac{2}{\sqrt\pi}|e^{-w^2}|
 \int_0^\infty e^{-2t\operatorname{Re}w-t^2}\,dt
 \le \frac{|e^{-w^2}|}{\sqrt\pi\operatorname{Re}w}.
\]
Since $e^{\pm jk_0R-w^2}=e^{-E^2R^2+k_0^2/(4E^2)}$, the spatial
summand is bounded by $C e^{-E^2R^2}$ for large $R$.
At $z=0$ take $w=jk_{zmn}/(2E)$ in the spectral sum.
Here $\operatorname{Re}w$ grows linearly with $s$ and
$w^2=(k_{xm}^2+k_{yn}^2-k_0^2)/(4E^2)$, yielding the majorant
$C e^{-(k_{xm}^2+k_{yn}^2)/(4E^2)}$. The self term is treated separately.
Finitely many regular low modes can be absorbed into $C$ for a fixed entry.

Each resulting one-dimensional factor has the form $e^{-h^2(i+\theta)^2}$
with $h>0$ and $|\theta|\le1/2$. For $K\ge0$,
\[
 \sum_{|i|>K}e^{-h^2(i+\theta)^2}
 \le 2e^{-h^2K^2}\sum_{r=1}^\infty e^{-h^2(r-1/2)^2}.
\]
For each omitted axis multiply this bound by the full sums on all other axes,
then add over axes. This proves \cref{eq:tailE}. In \cref{eq:Q3Dnpsp}
the rates $h$ are $L_\iota/(2\sqrt\beta)$ and $2\pi\sqrt\beta/L_\iota$,
respectively, with $\theta=0$. Choosing $K=\lceil\sqrt{\log(1/\varepsilon)}/h\rceil$
in each case gives $\bo(\varepsilon)$. Adding the finitely many contributions,
including the absolute errors of special-function evaluations, proves \cref{eq:truncerr}.
}
\end{proof}

{Counting each special-function call as one operation, we obtain the following per-entry work}{: a} surviving $s$-dimensional geometric lattice
sum uses $\bo(\log^s(1/\varepsilon))$ terms{, an} $s$-dimensional Gaussian Ewald sum uses
$\bo(\log^{s/2}(1/\varepsilon))$ terms{, and the} closed-form digamma, logarithm, and
cell-centered Lerch cases are $\bo(1)$ once the special functions are evaluated. Therefore all
singular entries have the conservative upper bound $\bo(\log^s(1/\varepsilon))$, with $s\le3$
{here}. In floating-point arithmetic, the error is the sum of this truncation error
and the roundoff of the special functions and finite sums; the experiments {of}
\cref{sec:results} show the transition to a double-precision roundoff floor.

\subsection{Complete-table convergence {and error propagation}}
\label{sec:err_table}
Let $\mathcal{I}$ be the index set of the cyclic kernel table and
let $n_c=|\mathcal{I}|$. Denote the exact cyclic kernel by $g=\{g_\ell\}_{\ell\in\mathcal{I}}$
and the computed kernel by $\widetilde{g}=g+e$, where $e=\{e_\ell\}_{\ell\in\mathcal{I}}$ is the
table error. If each entry is computed with a tolerance $|e_\ell|\le\varepsilon_\ell$,
then
\begin{equation}
\label{eq:tableerr}
\|e\|_1 \le \sum_{\ell\in\mathcal{I}}\varepsilon_\ell,
\qquad
\|e\|_\infty \le \max_{\ell\in\mathcal{I}}\varepsilon_\ell .
\end{equation}
Thus, for a fixed grid, the complete table converges in every finite-dimensional norm as the
entrywise tolerances go to zero. {For} a global table budget $\eta$, one sufficient
allocation is $\varepsilon_\ell=\eta/n_c$ for all entries, which gives $\|e\|_1\le\eta$.
The NPSP LGF case additionally requires the neutral-cell condition {of \cref{sec:nonsingular}}{,
which} should be enforced {numerically} on the discrete source vector before the FFT is
applied{; otherwise} the undefined zero-wave-number mode appears as an arbitrary additive
constant in the static potential rather than as a truncation error of the LGF table.

For the cyclic table, the exact and approximate discrete potentials are
\begin{equation}
\label{eq:discrete}
u_i = \sum_{j\in\mathcal{I}} g_{i-j}\,q_j,
\qquad
\widetilde{u}_i = \sum_{j\in\mathcal{I}} \widetilde{g}_{i-j}\,q_j,
\qquad i\in\mathcal{I},
\end{equation}
where the index difference is taken modulo the cyclic grid{, and $q$ denotes the vector of
grid sources in this subsection}. Let $\delta u=\widetilde{u}-u=e\circledast q$.

\begin{thm}[end-to-end cyclic-convolution error]
\label{thm:conv}
{For \cref{eq:discrete} computed exactly,}
\begin{equation}
\label{eq:converr}
\|\delta u\|_\infty \le \|e\|_1\|q\|_\infty,
\qquad
\|\delta u\|_2 \le \|\widehat{e}\|_\infty\|q\|_2 \le \|e\|_1\|q\|_2,
\end{equation}
where $\widehat{e}$ is the discrete Fourier transform of the kernel error {with no normalization in the forward transform}.
\end{thm}
\begin{proof}
The first inequality is Young's inequality for a finite cyclic group: for every $i$,
$|\delta u_i|\le\sum_j|e_{i-j}|\,|q_j|\le\|e\|_1\|q\|_\infty$. For the second inequality, cyclic
convolution is diagonalized by the discrete Fourier transform{,}
$\widehat{\delta u}=\widehat{e}\,\widehat{q}${, which} is unitary up to the normalization
convention{, so} the induced $\ell^2$ operator norm of cyclic convolution by $e$ is
$\|\widehat{e}\|_\infty$. The final inequality follows from
$|\widehat{e}_m|\le\sum_\ell|e_\ell|=\|e\|_1$.
\end{proof}

Combining \cref{eq:tableerr} and \cref{eq:converr} gives the direct design rule
\begin{equation}
\label{eq:design}
\|\widetilde{u}-u\|_2 \le \Bigl(\sum_{\ell\in\mathcal{I}}\varepsilon_\ell\Bigr)\|q\|_2 .
\end{equation}
For real Bloch phase shifts, the phase compensation in \cref{eq:transformed} multiplies vectors
by diagonal factors of unit modulus{, so} it does not amplify the $\ell^2$ or $\ell^\infty$
error norms; it only changes the cyclic kernel to which \cref{thm:conv} is applied. With a
backward-stable FFT, the computed result satisfies the same bound plus the usual
FFT roundoff, of order $u_{\mathrm{mach}}\log n_c$ times the relevant Fourier-domain
kernel and source norms.

\subsection{{Error at the non-uniform points}}
\label{sec:err_nu}
\begingroup\ignorespaces
The potential at the non-uniform points, \cref{eq:correct}, has two error sources: the error of
the PGF table, which enters through step 2, and the interpolation error of steps 1 and 3. The
correction of step 4 uses the exact free-space kernel and the exact weights and adds neither.

{
Write $U_m(g)$ for the output of all four steps with table $g$, holding the
stencils, near sets, phases, and corrections fixed. With $u$ as in \cref{eq:sum},
\[
 U_m(g+e)-u(\rr_m)=[U_m(g+e)-U_m(g)]+[U_m(g)-u(\rr_m)].
\]
The first difference isolates the table error.}
Let $q$ again denote the sources at the non-uniform points and
let $\Lambda=\max_m\sum_{g\in S_m}|w_{m,g}|$ be the Lebesgue constant of the interpolation.

\begin{cor}[table error at non-uniform points]
\label{cor:nu}
For real {phase} shifts,
\begin{equation}
\label{eq:nuerr}
\max_{m}{|U_m(g+e)-U_m(g)|} \le \Lambda^2\,\|e\|_\infty\,\|q\|_1 .
\end{equation}
\end{cor}
\begin{proof}
The Bloch factors in \cref{eq:project,eq:interp} have unit modulus. By \cref{eq:project}, the
grid sources satisfy $\sum_b|q^g_b|\le\sum_n|q_n|\sum_{g\in S_n}|w_{n,g}|\le\Lambda\|q\|_1$. The
error of the grid potential is the cyclic convolution of $e$ with the grid sources, and Young's
inequality gives $|\delta u^g_a|\le\|e\|_\infty\,\Lambda\|q\|_1$ for every node. By
\cref{eq:interp}, the error at a point is bounded by
$\sum_{g\in S_m}|w_{m,g}|\max_a|\delta u^g_a|\le\Lambda^2\|e\|_\infty\|q\|_1$. Step 4 does not
involve the table.
\end{proof}

With a uniform {absolute entrywise error bound} $\varepsilon$, the table contributes at most
$\Lambda^2\varepsilon\|q\|_1$ to the potential at every point. For the tensor-product Lagrange
stencil, {$\Lambda$ is bounded by the cube} of the one-dimensional Lebesgue constant on the central
interval{, which} equals $1$, $1.25$, and $1.39$ for $\ord=1$, $3$, and $5$,
{giving upper bounds of approximately $1$, $1.95$, and $2.69$, respectively.}

{
For the second difference, put $\Delta=\max_\iota\Delta_\iota$ and
$h_m=\max_{a\in S_m}|\rr_a-\rr_m|$, using unwrapped coordinates.
Assume that for some fixed $0<\theta<1$ every uncorrected image satisfies
\[
 h_m+h_n\le\theta d,\qquad d=|\rr_m-\rr_n-\LL_{\ii}|>\DER .
\]
A sufficient condition is $2\max_m h_m\le\theta\DER$.
The reverse triangle inequality then bounds all distances on the product of
the two stencil hulls below by $(1-\theta)d$.
For bounded $|k_0|d$, derivatives of order $\ord+1$ of this free-space term
are $\bo(d^{-\ord-2})$, giving relative error $\bo((\Delta/d)^{\ord+1})$.

For the full potential let $H_{mn}$ be the complete kernel in the two arguments
with the selected near terms subtracted as in \cref{eq:correct}, extended
smoothly across their singularities. Suppose its pure derivatives of order
$\ord+1$ in each of the six coordinates are bounded on the product hull by
$B_{mn}$. Telescoping the six one-dimensional interpolation operators and
applying the Lagrange remainder in each coordinate gives
\[
 |U_m(g)-u(\rr_m)|\le C_{\ord}\Delta^{\ord+1}
 \sum_n |q_n| B_{mn},
\]
since each preceding interpolation has bounded norm for fixed order.
This argument avoids summing absolute errors over a conditionally convergent
image expansion. For fixed sources and $\DER$ with uniformly bounded derivatives,
the error is $\bo(\Delta^{\ord+1})$. The coarse grids in \cref{sec:res_nu}
need not satisfy the sufficient separation condition.}
\par\endgroup

\subsection{Work and storage complexity}
\label{sec:err_cost}
Let $\mathcal{P}$ be the set of periodic directions treated cyclically and
$p=|\mathcal{P}|$. The padded {and the} cyclic
{constructions} {have}
\begin{equation}
\label{eq:np}
n_p = \prod_{\iota\in\{x,y,z\}}(2N_\iota-1)
\qquad\text{{and}}\qquad
n_c = \prod_{\iota\in\mathcal{P}}N_\iota\prod_{\iota\notin\mathcal{P}}(2N_\iota-1)
\end{equation}
kernel entries in three dimensions{, respectively}. The storage is therefore $\bo(n_c)$, and
the FFT application cost is $\bo(n_c\log n_c)$. For comparable grid sizes $N_x\sim N_y\sim N_z$,
the size ratio $n_p/n_c$ tends to $2^p$, which gives the factors of two, four, and eight for one,
two, and three periodic directions. The element-wise Bloch phase multiplications cost $\bo(n_c)$
and do not change the asymptotic complexity.

Kernel-table construction costs {the sum of the costs of the selected PGF/LGF representations
over the $\bo(n_c)$ entries of the complete table.} {The polylogarithmic term counts in \cref{sec:err_formula}
hold at fixed offsets. Their constants can grow under grid refinement, as
\cref{eq:truncK} illustrates.} {Caching the constants} that are
independent of the displacement index {(\cref{sec:pgf_table})} reduces the table-build
prefactor; it does not alter the $\bo(n_c)$ storage or {the} $\bo(n_c\log n_c)$ FFT
application cost.

\begingroup\ignorespaces
{
Let $K=\sum_m|\OER(m)|$, counting images with multiplicity.
For fixed interpolation order, storing and applying the corrections costs
$\bo(K)$ space and work. After preprocessing, each evaluation costs
$\bo(N+K+n_c\log n_c)$ operations and requires $\bo(N+K+n_c)$ storage.
If $n_c=\bo(N)$ and $K=\bo(N)$, these bounds reduce to $\bo(N\log N)$
and $\bo(N)$, respectively. Bounded occupancy per grid box and bounded
$\DER/\Delta_\iota$ in every direction suffice for linear $K$.
Clustering or refinement at fixed physical radius can lead to quadratic $K$.}
{Under the same bounded-neighborhood assumptions, the near- and far-cell method} of~\cite{ai2024fftpim} has the same complexity{; the} present
method reduces the constants {(\cref{sec:nu_summary})}{, with} the
grid-to-grid transform smaller by $n_p/n_c$.
\par\endgroup

\section{Numerical results}
\label{sec:results}
We validate the analytical singular formulas against extrapolation from nearby nonsingular
points, test the formula-level and end-to-end error bounds, and report FFT memory/runtime
benchmarks. {We then test the complete
procedure of \cref{sec:nonuniform} for non-uniform points{, first for accuracy
and then for the performance of the production GPU code}.} Runtime numbers are implementation
benchmarks {that} depend on the FFT library, array sizes, {and} cache behavior.

\subsection{Singular-formula validation {and error control}}
\label{sec:res_sing}
\begin{figure}[tbp]
\centering
\includegraphics[width=\textwidth]{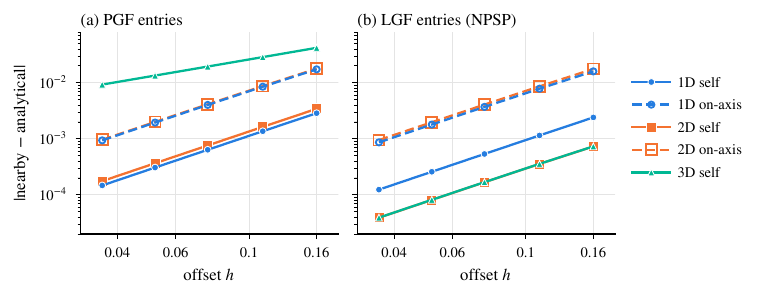}
\caption{Singular-limit validation for representative PGF {entries (a)} and LGF {entries
(b)}. Nearby nonsingular values are evaluated at decreasing offsets {$h$} and compared with
the direct analytical singular value. {For self terms we subtract $G_0(h)$ before taking the absolute difference.
Each marker represents a computed sample.} {The two on-axis curves
nearly coincide in each panel, as do the two- and three-dimensional self curves in (b).}}
\label{fig:singular}
\end{figure}

We compare analytical values at singular points with values from nearby nonsingular
locations. The representative parameters are $L_x=1$, $L_y=2$, $L_z=3$, $k_0=1-0.1j$,
$k_{x0}=0.3$, $k_{y0}=0.7$, and $k_{z0}=0.4$ where applicable. For on-axis tests, $x=L_x/2$. {
We sample five offsets $h=0.036,0.052,0.075,0.11,0.16$ and fit a quadratic
in $h$ to each regularized self term or on-axis test series.
\Cref{fig:singular} shows the pointwise differences before fitting.
The absolute differences between the fitted intercepts and the direct values
range from $1.10\times10^{-5}$ to $1.84\times10^{-5}$ for the six self terms
and from $3.11\times10^{-4}$ to $3.23\times10^{-4}$ for the four on-axis terms.
These tests check consistency with the limiting values.}
{The direct formulas are also cheaper than the extrapolation that they replace. In a
function-level benchmark at tolerance $10^{-8}$ (\cref{sec:sm_speed}), they have median runtimes
from 0.001 to 0.140~ms, against 0.148 to 3.635~ms for extrapolation from five nearby offsets, with
measured speedups from $13.51\times$ to $4543.09\times$. The error bounds of \cref{sec:error}
were tested in three experiments, which are detailed in \cref{sec:sm_err}. When the requested tolerance is tightened from $10^{-4}$ to $10^{-12}$, the
error of the one-dimensional on-axis Lerch entry decreases from $5.3\times10^{-5}$ to
$5.2\times10^{-13}$, and the paired Bessel and Ewald examples reach the double-precision floor.
The measured $\ell^2$ error of a cyclic convolution with an approximate table decreases from
$8.8\times10^{-9}$ to $3.6\times10^{-16}$ over the same sweep and remains below the bounds of
\cref{thm:conv}. For $128^3$ grids, the standard-to-cyclic size ratios from \cref{eq:np}
are 1.99, 3.97, and 7.91 for \mbox{one-,} \mbox{two-,} and three-dimensional periodicity.}

\subsection{{Periodic grid-to-grid} FFT superposition performance}
\label{sec:res_fft}
We compare the FFT convolution {of} the phase-compensated cyclic-table method
(built on the complete kernel of \cref{sec:pgf}) with the standard padded approach. {This is
the grid-to-grid superposition of \cref{sec:grid}, i.e., step 2 of the non-uniform procedure, {with}
the sources located at the grid nodes.} {For sources on a uniform grid, it is the complete
computation, and the gains reported here are the complete gains.} We set $N_x=N_y=N_z=N_D$,
{$N_g$}${}=N_x\times N_y\times N_z${, and} $D_\iota=L_\iota$ {in each} periodic
direction {(periodic boundary condition)}.

\begin{figure}[tbp]
\centering
\begin{tabular}{@{}c@{\hspace{0.04\textwidth}}c@{}}
\includegraphics[width=0.46\textwidth]{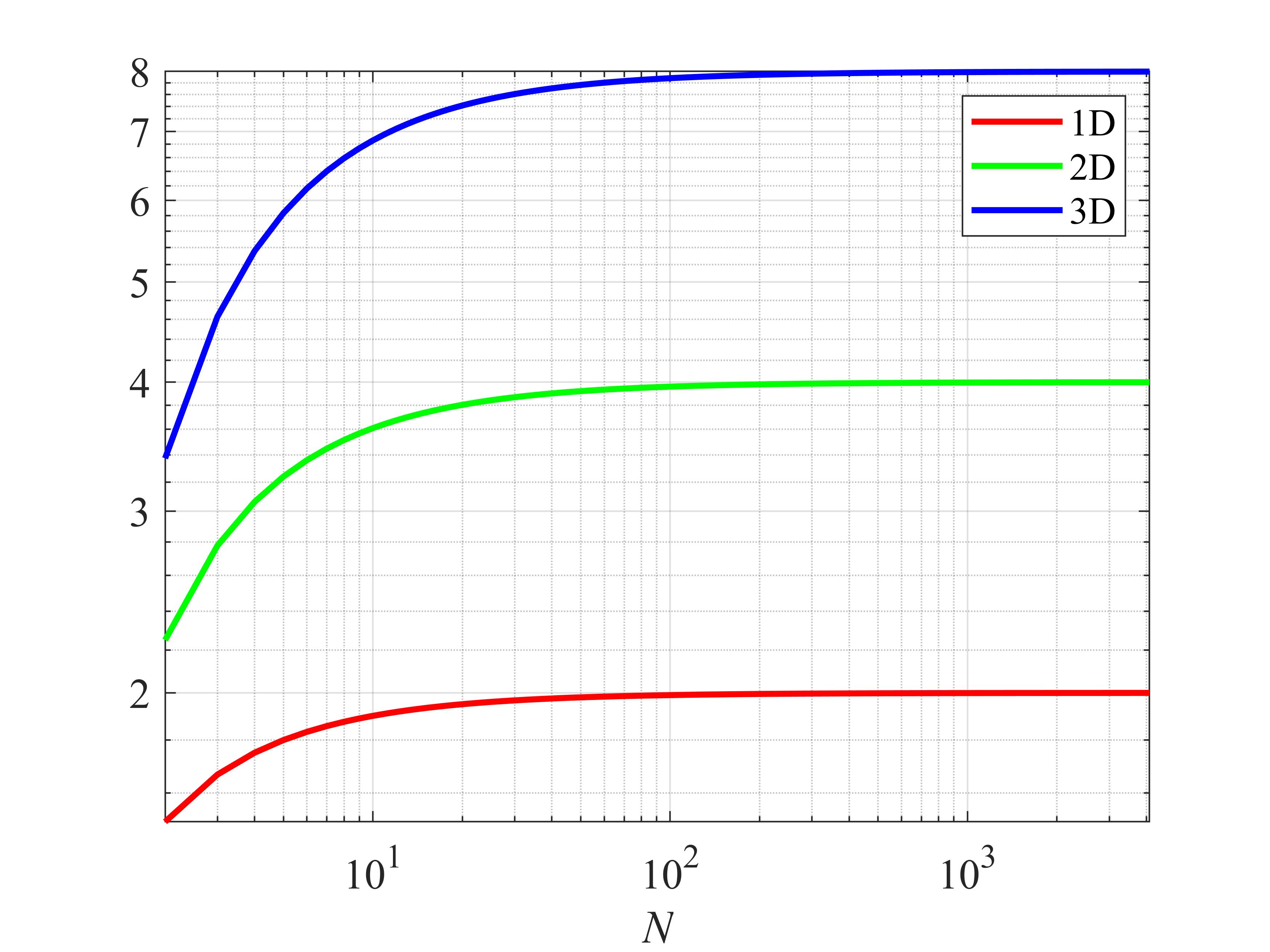} &
\includegraphics[width=0.46\textwidth]{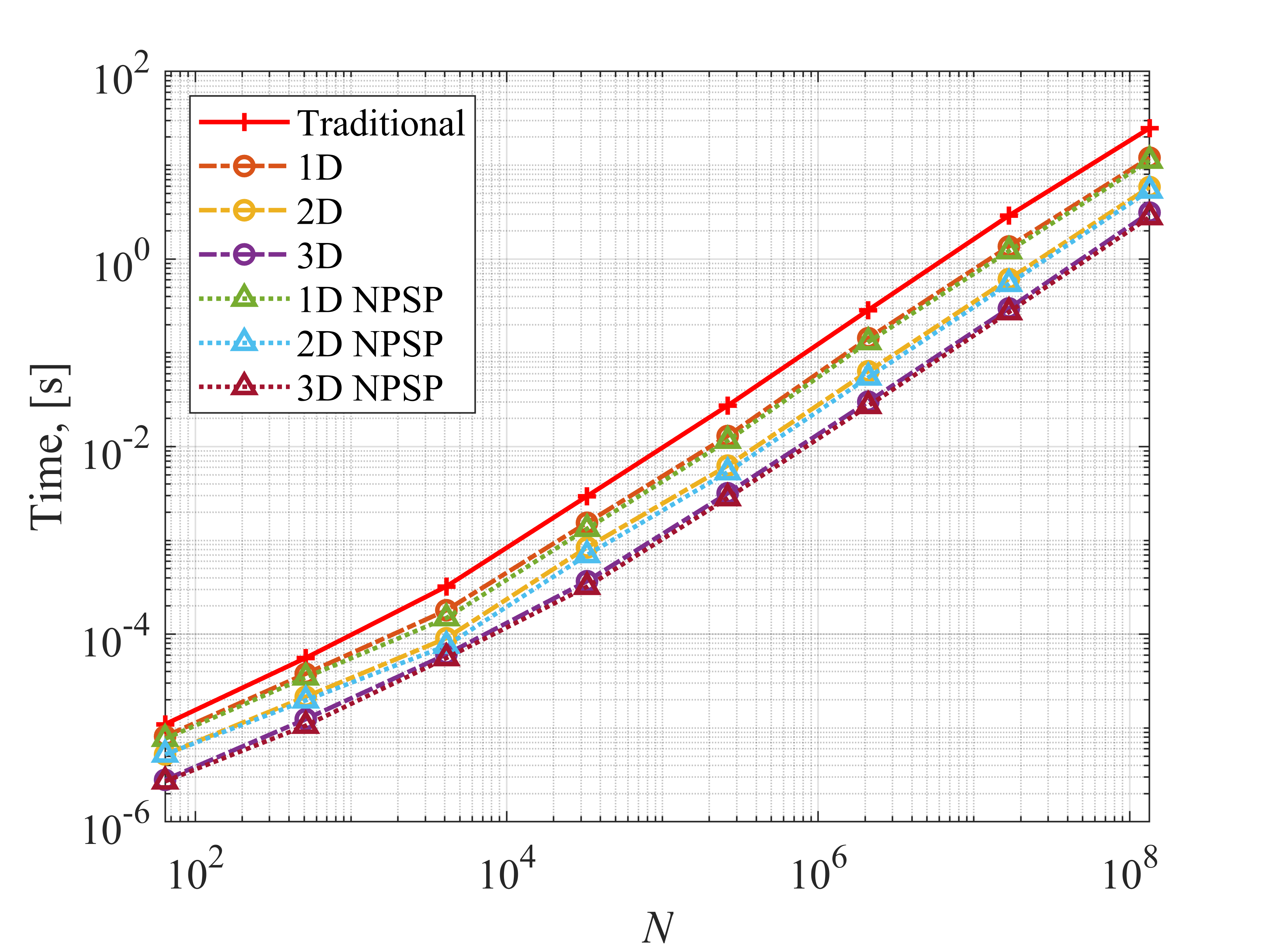}\\[-2pt]
{\footnotesize\upshape (a)} & {\footnotesize\upshape (b)}
\end{tabular}
\caption{{Effect of the reduced FFT embedding. (a)} Memory reduction from using cyclic directions
in the FFT embedding{: the} standard padded array size divided by the phase-compensated cyclic
array size for \mbox{one-,} \mbox{two-,} and three-dimensional periodicity. {(b)} Runtime{:
cross} markers show the standard padded convolution, circle markers show the phase-compensated
cyclic method for nonzero wave number, and triangle markers show the NPSP case. {The
horizontal axis {in (b)} is the number of grid nodes, denoted $N_g$ in the text.}}
\label{fig:fft}
\end{figure}

\Cref{fig:fft}{(a)} shows the ratio between the memory used by the standard method, which extends
the total size to $(2N_D-1)^3$, and the proposed method, which extends only nonperiodic
directions. The element-wise operations for phase shifts {need no}
extra storage, so the memory results are unchanged by phase shifts. For large grids,
the ratios approach two, four, and eight for \mbox{one-,}
\mbox{two-,} and three-dimensional periodicity.

We then compare runtimes{, measured with} Intel MKL on a single thread of an AMD 5950X CPU.
The nonperiodic direction is zero-padded to exactly twice its original size, so the total size
is even. Under this setup, the memory use of the standard method is exactly two, four, and eight
times larger for \mbox{one-,} \mbox{two-,} and three-dimensional {periodicity}. We test problem
sizes of $4^3$, $8^3$, $16^3$, $32^3$, $64^3$, $128^3$, $256^3$, and $512^3$. \Cref{fig:fft}{(b)}
shows that the nonzero-wave-number cases have runtimes close to the NPSP cases{, so}
the overhead {of} the element-wise phase operations is small compared with the FFT
cost for these problem sizes. For moderately large {$N_g$} in this implementation, the
standard method is, on average, {about} $2.3\times$, $4.9\times$, and $9.8\times$ slower
than the proposed method for \mbox{one-,} \mbox{two-,} and three-dimensional {periodicity}.

\subsection{{Non-uniform superposition}{: accuracy and production performance}}
\label{sec:res_nu}
\begingroup\ignorespaces
We {first} test {the accuracy of} the complete procedure of \cref{sec:nu_summary} for $N=1000$
points drawn independently from a uniform random distribution in the unit cell, with random source
strengths{, in a serial double-precision implementation}. The reference
is the direct evaluation of \cref{eq:sum}, in which the PGF is evaluated at all $N^2$ non-uniform
offsets {(hence the small $N$)}, and we report the relative error {$\|U(g+e)-u_{\mathrm{ref}}\|_2/\|u_{\mathrm{ref}}\|_2$} over
the points. The parameters are those of \cref{sec:res_sing}: $L_x=1$, $L_y=2$, $L_z=3$,
$k_0=1-0.1j$, and $\kk=(0.3,0.7,0.4)$ for three-dimensional periodicity. For two-dimensional
periodicity, $L_x=1$, $L_y=2$, $\kk=(0.3,0.7,0)$, and the points occupy $0\le z\le1$; for
one-dimensional periodicity, $L_x=1$, $\kk=(0.3,0,0)$, and the points occupy $0\le y,z\le1$. In the NPSP case, $k_0=0$,
$\kk=\mathbf{0}$, and the sources are real with zero sum. The grid has the same spacing $\Delta$
in all directions, the correction radius is $\DER=0.25$, and the nonperiodic directions are
zero-padded and mirrored as usual. The table entries are computed to a tolerance of $10^{-14}$,
so the measured error is the interpolation error of \cref{sec:err_nu}. For three-dimensional
periodicity, the correction \cref{eq:correct} contains 11{,}878 terms, about 12 per point
including the self term, of which 1{,}722 are near images.

\begin{figure}[tbp]
\centering
\includegraphics[width=\textwidth]{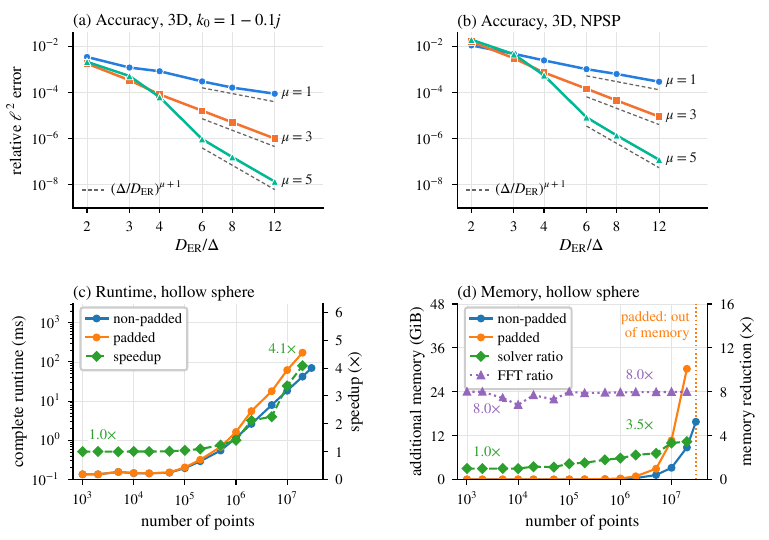}
\caption{{Non-uniform points. (a), (b)} {Accuracy of the non-uniform procedure for $N=1000$ random
points and $\DER=0.25${: relative} error against the number of grid spacings per correction radius
for interpolation orders $\ord=1$, $3$, and $5$, with three-dimensional periodicity{, (a)
in the wave-propagating case and (b) in the NPSP case} {(serial double-precision
implementation)}{. The} dashed lines show the slopes $(\Delta/\DER)^{\ord+1}$.} {(c), (d) GPU code
for points on a hollow sphere (two concentric spherical surfaces of radii 8 and 9 in a periodic cube
of side 20): (c) complete runtime, including the near correction (left axis), and padded/non-padded
runtime ratio (right axis); (d) additional solver memory after a complete potential evaluation,
without the device baseline, the original coordinates, and the input and output arrays (left axis),
and padded/non-padded ratios of this memory and of the FFT buffer plus kernel spectrum (right
axis). The padded layout runs out of device memory at $3\times10^7$ points (dotted line) and has no
value there.}}
\label{fig:nu}
\end{figure}

\newcommand{\nutablerows}{%
3D & $1-0.1j$ & $32\times64\times96$ & $8.2\times10^{-5}$ & $5.1\times10^{-6}$ & $6.3\times10^{-5}$ & $1.6\times10^{-7}$ \\
3D, NPSP & $0$ & $32\times64\times96$ & $7.3\times10^{-4}$ & $4.5\times10^{-5}$ & $5.5\times10^{-4}$ & $1.4\times10^{-6}$ \\
2D & $1-0.1j$ & $32\times64\times76$ & $2.2\times10^{-4}$ & $1.4\times10^{-5}$ & $1.7\times10^{-4}$ & $4.6\times10^{-7}$ \\
1D & $1-0.1j$ & $32\times76\times76$ & $3.9\times10^{-4}$ & $2.4\times10^{-5}$ & $3.0\times10^{-4}$ & $8.4\times10^{-7}$ \\}

\begin{table}[tbp]
\caption{{Relative error of the potential at $N=1000$ non-uniform points for $\DER=0.25$.
The FFT size is given for $\Delta=1/32$ and $\ord=3$; periodic directions use the length
$N_\iota$, and nonperiodic directions are zero-padded.}}
\label{tab:nu}
\centering\footnotesize
\begin{tabular}{@{}llccccc@{}}
\toprule
 & & & \multicolumn{2}{c}{$\ord=3$} & \multicolumn{2}{c}{$\ord=5$}\\
\cmidrule(lr){4-5}\cmidrule(l){6-7}
periodicity & $k_0$ & FFT size & $\Delta=1/16$ & $\Delta=1/32$ & $\Delta=1/16$ & $\Delta=1/32$\\
\midrule
\nutablerows
\bottomrule
\end{tabular}
\end{table}

\Cref{fig:nu}{(a) and (b) show} the error for three-dimensional periodicity as the grid is refined
at a fixed correction radius. {The observed fine-grid trend is consistent with} $(\Delta/\DER)^{\ord+1}$, {as discussed in \cref{sec:err_nu}. The measured ratios below include
cases outside the sufficient separation condition.} In the wave-propagating case, halving the spacing from $\DER/\Delta=6$ to
$12$ reduces the error by factors of $3.4$, $16$, and $69$ for $\ord=1$, $3$, and $5$, against
the estimates $4$, $16$, and $64$. At $\DER/\Delta=8$, the errors are $1.6\times10^{-4}$,
$5.1\times10^{-6}$, and $1.6\times10^{-7}$. On the coarsest grids the stencils of the higher
orders are wider than the correction region, $(\ord+1)\Delta>\DER$, and raising the order
brings little or no gain. The NPSP case {(\cref{fig:nu}(b))} follows the same rates at a higher {relative error}.
\Cref{tab:nu} lists the errors for all periodicities. The one- and two-dimensional cases, which
use the cyclic table in the periodic directions and the standard embedding in the nonperiodic
ones, converge at the same rates: for $\ord=3$, halving the spacing reduces the error by a factor
of $16$ in all three cases. Their errors are {up to about five times} larger than in the three-dimensional case;
the same number of points occupies a smaller cell.

{Additional tests are reported in \cref{sec:sm_nu}.} {For $\Delta=1/32$ and $\ord=3$, the error
rises from $5.1\times10^{-6}$ to $9.9\times10^{-4}$ if only the direct terms are corrected and to
$9.8\times10^{-4}$ if the near images are included without their phase factors. If the zero-offset
entry $\Qp$ of the table is set to zero, the error is $1.2\times10^{-2}$ for both $\Delta=1/16$ and
$\Delta=1/24$ and no longer decreases with the grid spacing.} {Perturbing} {the table entries
changes the potential in proportion, within the bound of \cref{cor:nu}.}
\par\endgroup

{We next benchmark the single-precision GPU implementation of the non-uniform procedure, the
NUFFT code, on an NVIDIA GeForce RTX 5090 with 32~GB of device memory. The problem is three-dimensional periodic
Laplace superposition, $k_0=0$ and $\kk=\mathbf{0}$, with neutral source strengths. The hollow
sphere is represented by two concentric spherical surfaces of radii 8 and 9, centered in a
periodic cube of side 20. Half the points are sampled uniformly in area on each surface,
with a reproducible random seed. The points thus form a thin shell, as in surface problems, while the
grid fills the whole cell, so the FFT takes a larger share of the time and memory than for points
that fill a volume: a favorable case for the reduced embedding. The sweep spans $10^3$ to $3\times10^7$ points. Both layouts use
interpolation order $\ord=1$, a target of eight points per occupied grid box, and a
near-correction radius of two boxes. Grid spacing is selected from the occupied-box density;
the full periodic cell is then covered at no coarser spacing, with FFT-friendly grid lengths.
The layouts share this physical grid and differ only in the convolution embedding.}

{Both layouts retain the prepared source halo for fast exact near correction and the
cached inverse permutation for returning the potential to its original point order. Only scalar
potential is evaluated. Plan construction, charge mapping, and halo preparation are outside
the timing. Each plotted runtime is the median of three independent process means, with
three warm-up evaluations followed by 15 timed evaluations per process. \Cref{fig:nu}(c)
reports complete potential evaluation, including projection, FFT convolution, interpolation,
exact near correction, and output gather; its right axis gives the padded/non-padded runtime
ratio. At $2\times10^7$ points, the largest size at which both layouts run, the physical grid
has $640^3$ cells, and the FFT sizes are $1280^3$ and $640^3$ for the padded and non-padded
layouts. Complete runtime falls from 172 to 42~ms, a speedup of $4.1\times$.}

{The gain comes mainly from FFT convolution, which decreases from 144 to 14~ms.
Projection and interpolation remain approximately 1.1 and 3.2~ms, respectively, in both layouts;
output gather takes 0.26~ms, and near correction takes about 27~ms. The separately measured
far-field pipeline decreases from 148 to 19~ms ($8.0\times$). FFT convolution accounts for about
82\% of the sum of all separately timed stages with padding and 31\% without it; near
correction becomes the largest non-padded stage. Independent stage synchronization and fusion
in the complete evaluation mean that the stage sum need not equal the directly measured
complete runtime.}

{\Cref{fig:nu}(d) reports the additional solver memory after complete potential evaluation:
the device residency without the GPU runtime baseline, the original point coordinates, and the
input and output arrays. It includes the internal reordered arrays, the prepared halo, the cached
reordering, and the FFT arrays. At $2\times10^7$ points it decreases from 30.3 to 8.8~GiB, a factor
of $3.5$. The FFT buffer and kernel spectrum decrease from 15.6 to 2.0~GiB, a factor of $8.0$,
consistent with removing the near-doubling of each FFT dimension. The reduction in solver memory is
smaller because point-related solver storage remains. The total device residency decreases from
31.2 to 9.7~GiB, a factor of $3.2$; the padded layout then fills the device. At $3\times10^7$
points it runs out of memory, while the non-padded layout completes the evaluation in 70~ms with
15.8~GiB of additional memory; the latter runs out of memory at $5\times10^7$ points, the next
size tested.}

{Even in this favorable case, the gain of the complete evaluation, $4.1\times$, is well below
that of the FFT convolution, which is about ten times faster with arrays eight times smaller: the
GPU FFT is efficient, and the unchanged stages and storage account for most of the non-padded time
and memory. The gain grows with the size, from none below about $10^5$ points to
$1.4\times$ at $10^6$, $3.4\times$ at $10^7$, and $4.1\times$ at $2\times10^7$.}

{For points that fill a volume, the grid has fewer nodes per point and the benefit is smaller.
Separate dense random-point benchmarks in the same periodic cube, with the same interpolation
parameters and cached output gather, show far-field speedups of about $1.2$--$1.6\times$ only from
about $2\times10^6$ points, with $1.5\times$ at $5\times10^8$ points, the largest set. The complete
evaluation gains less, since the near correction is unchanged, and the device memory decreases by a
factor of only about $1.1$.}

{Three further points apply to non-uniform sources. First, the memory reduction raises the
largest problem that fits on a given device, here from $2\times10^7$ to $3\times10^7$ points among
the sizes tested. Second, only the scalar potential was timed
here; evaluations that need several transforms per pass, such as fields obtained as gradients or
vector sources, have a larger FFT share, and a larger gain can be expected. Third, independently of
the point distribution, the method uses one grid and one table, without the near- and far-cell
splitting of~\cite{ai2024fftpim}.}

\section{Conclusion}
\label{sec:conclusion}
{We presented an FFT-based method for the superposition sum over non-uniform sources and
co-located observers in a periodic unit cell. The sources are projected onto one uniform
grid, the grid-to-grid superposition is evaluated with a complete PGF table, the
potential is interpolated to the observers, and the singular near interactions are {corrected
with} the free-space terms of the direct interaction and {all required phase-shifted near}
images. Because the PGF is fully calculated, no near- and far-cell splitting is needed, and the
{correction does not modify the PGF}.}

{The method requires the PGF at the singular offsets of the grid. For these, we} presented
convergent analytical formulas for the singular entries of free-space periodic Green's functions
and their no-phase static periodic limit. The formulas cover \mbox{one-,} \mbox{two-,} and three-dimensional
on-axis, on-plane, and self-potential entries; {each} converges exponentially at the singular
point itself {and avoids extrapolation from nearby offsets.}
{Together} with established Floquet and Ewald representations for nonsingular entries, they
form a complete {cyclic kernel table, with which the} periodic directions {require
neither zero padding nor table mirroring{, directly without a phase shift and after}}
Bloch-envelope phase compensation {with one}{. This reduces} the FFT embedding {by
factors of up to two, four, and eight for one, two, and three periodic directions} while retaining
{$\bo(N_g\log N_g)$} complexity. The error analysis gives entrywise truncation convergence,
complete-table convergence, and norm bounds for table-error propagation through the final cyclic
convolution {and to the potential at the non-uniform points}. Numerical experiments confirmed
tolerance tracking down to the double-precision floor, agreement with quadratic-fit extrapolation
within its $10^{-5}$ to $10^{-4}$ residual, end-to-end error bounds, faster direct singular
evaluation, and the expected FFT embedding-size reduction. {For non-uniform points, the error
decreases with the grid spacing at the rate set by the interpolation order.} {For sources on a uniform grid, the embedding reduction is the gain of the complete
computation. For non-uniform points, the unchanged stages reduce it: for $2\times10^7$ points on a hollow
sphere, GPU measurements show a $4.1\times$ speedup of the complete potential evaluation and a
$3.5\times$ reduction in additional solver memory, with an $8.0\times$ reduction in FFT-array storage;
dense, volume-filled point distributions gain less.}

\section*{Code availability}
The reference implementation of the singular formulas in \cref{sec:pgf} and the FFT scheme of
\cref{sec:grid} is available at \url{https://github.com/UCSD-CEM/CompletePGF}.

\section*{Acknowledgments}
This work was supported in part by the Quantum Materials for Energy Efficient
Neuromorphic-Computing (Q-MEEN-C), an Energy Frontier Research Center funded by the U.S. Department
of Energy, Office of Science, Basic Energy Sciences, under Award No.\ DE-SC0019273; and in part by
the Binational Science Foundation under grant \#2022346.

This work used the Purdue Anvil cluster at the Rosen Center for Advanced Computing (RCAC), Purdue
University, and the Delta cluster at the National Center for Supercomputing Applications (NCSA),
University of Illinois Urbana-Champaign, through allocation ASC200042 from the Advanced
Cyberinfrastructure Coordination Ecosystem: Services \& Support (ACCESS)
program~\cite{boerner2023}, which is supported by National Science Foundation grants \#2138259,
\#2138286, \#2138307, \#2137603, and \#2138296.

\section*{Declaration of competing interest}
The authors declare that they have no known competing financial interests or personal
relationships that could have appeared to influence the work reported in this paper.

\section*{Disclosure on AI Use}
The authors conceived the research and developed the core algorithms independently,
without AI assistance. They carried out the original mathematical derivations by hand
before using generative AI in this work.
During subsequent revision and submission preparation, the authors used OpenAI
ChatGPT/Codex and Anthropic Claude to assist with proofreading, drafting and revising
text, checking and refining proofs and error estimates, developing reference and
verification code, running numerical checks, and preparing figures, \LaTeX{} files, and
submission materials. The authors assume responsibility for all content.

\clearpage
\section*{Supplementary material}
\suppressfloats[t]
\setcounter{section}{0}
\setcounter{figure}{0}
\setcounter{table}{0}
\renewcommand{\thesection}{SM\arabic{section}}
\renewcommand{\thefigure}{SM\arabic{figure}}
\renewcommand{\thetable}{SM\arabic{table}}
\renewcommand{\theHsection}{supp.\arabic{section}}
\renewcommand{\theHfigure}{supp.\arabic{figure}}
\renewcommand{\theHtable}{supp.\arabic{table}}
\section{Error-analysis experiments}
\label{sec:sm_err}
\begin{figure}[htbp]
\centering
\includegraphics[width=\textwidth]{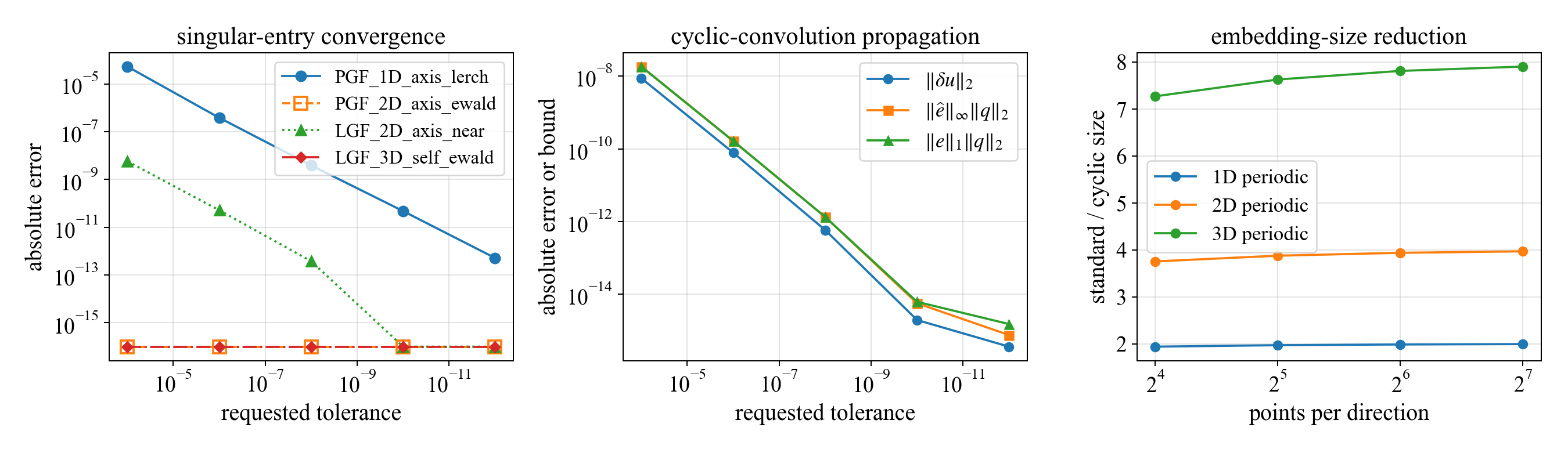}
\caption{Error-control and embedding checks. Left: entrywise convergence of representative
singular formulas as the requested tolerance is tightened. Middle: measured cyclic-convolution
error from an approximate LGF table, together with the spectral and $\ell^1$ bounds in
\cref{thm:conv}. Right: deterministic standard-to-cyclic FFT table size ratios from
\cref{eq:np}.}
\label{fig:errchecks}
\end{figure}

\Cref{fig:errchecks} reports three checks corresponding to the analysis in \cref{sec:error}. The
left panel compares representative singular entries with a tighter reference evaluation using
maximum index cap 600 and tolerance $10^{-14}$. The general one-dimensional PGF on-axis Lerch
case decreases from $5.3\times10^{-5}$ at requested tolerance $10^{-4}$ to $5.2\times10^{-13}$ at
requested tolerance $10^{-12}$. The near-axis two-dimensional LGF paired Bessel case decreases
from $5.8\times10^{-9}$ to the double-precision floor over the same tolerance sweep. The two
Ewald examples are already near roundoff for these parameters, consistent with the strong
Gaussian truncation.

The middle panel tests the propagation bound in \cref{thm:conv}. We form a one-dimensional
cyclic row of a two-dimensional LGF table with {$N_x=64$}, enforce source neutrality, and
compare each tolerance with a $10^{-14}$ reference table. The measured $\ell^2$ convolution error
decreases from $8.8\times10^{-9}$ at requested tolerance $10^{-4}$ to $3.6\times10^{-16}$ at
requested tolerance $10^{-12}$, and remains below both the spectral bound
$\|\widehat{e}\|_\infty\|q\|_2$ and the conservative $\|e\|_1\|q\|_2$ bound. The right panel
shows the deterministic embedding-size reduction from \cref{eq:np}; for $128^3$ grids the
standard-to-cyclic size ratios are 1.99, 3.97, and 7.91 for \mbox{one-,} \mbox{two-,} and three-dimensional
periodicity.

\section{Function-level speed benchmark}
\label{sec:sm_speed}
We benchmark the direct analytical singular formulas against extrapolation from nearby
nonsingular offsets, {one possible fallback for implementations based only on nonsingular spectral series.} All timings use tolerance $10^{-8}$, maximum shell
count 35, and five nonsingular offsets for the quadratic fit.

For non-self two-dimensional PGF entries on the plane $z=0$, direct evaluation uses the Ewald
representation \cref{eq:ewald2d}. For NPSP on-axis LGF entries, the two-dimensional case uses the
paired series \cref{eq:paired}, and the one-dimensional case uses the digamma identity
\cref{eq:digamma}. These forms avoid auxiliary sums that converge slowly near singular axes.

\begin{figure}[tbp]
\centering
\includegraphics[width=\textwidth]{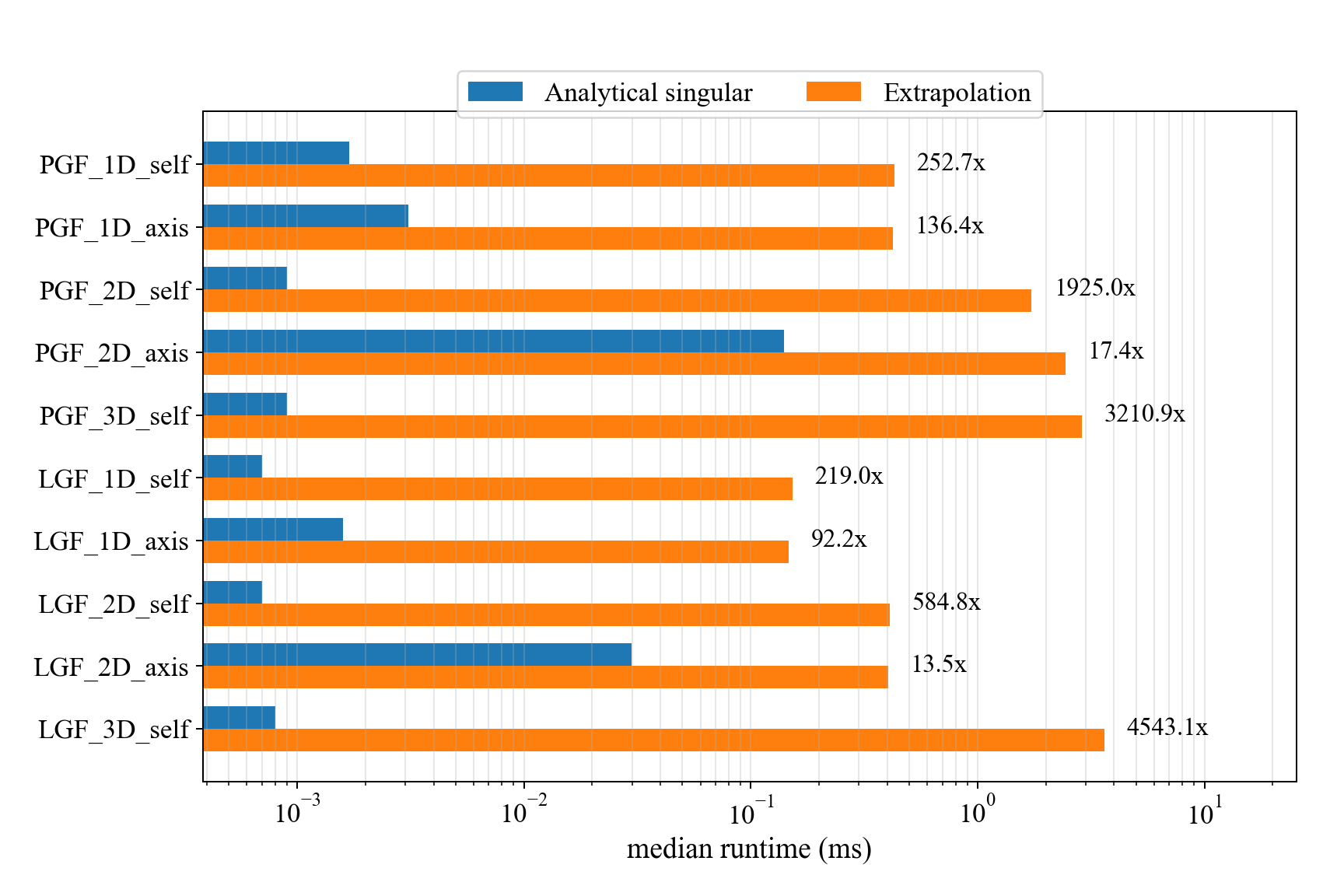}
\caption{Function-level cost of singular-entry evaluation. Direct analytical formulas are
compared with polynomial extrapolation from five nearby nonsingular offsets, {a fallback when} only nonsingular spectral/Floquet evaluators are available. Reusable
fixed-parameter constants are evaluated before timing, so the reported direct costs represent
repeated table construction with {an unchanged table parameter set}. The horizontal axis is
logarithmic; annotations give the
extrapolation/direct median runtime ratio.}
\label{fig:speed}
\end{figure}

\Cref{fig:speed} compares direct singular evaluation with the extrapolation procedure. The direct
formulas have median runtimes from 0.001 to 0.140~ms, while the extrapolation workflow requires
0.148 to 3.635~ms. The two-dimensional on-axis entries, which are the least separated cases in
this benchmark, still show $17.42\times$ for the PGF and $13.51\times$ for the LGF. Across all
tested singular entries, direct analytical evaluation is faster, with measured speedups from
$13.51\times$ to $4543.09\times$. The largest ratios occur for self terms, where constants tied
to the fixed period and wave-number set are reused during repeated kernel-table population.

Thus, the analytical singular entries remove the offset selection and polynomial fit required by
extrapolation while keeping the per-entry work bounded as in \cref{sec:pgf_trunc}.

\section{Additional tests for non-uniform points}
\label{sec:sm_nu}
\begingroup\ignorespaces
{The following tests use the setup of \cref{sec:res_nu}.}

\emph{Near images and phase factors.} We repeat the three-dimensional wave-propagating case with
$\Delta=1/32$ and $\ord=3$, for which the error is $5.1\times10^{-6}$, with parts of the
correction \cref{eq:correct} removed. If only the direct terms are corrected, the error is
$9.9\times10^{-4}${; if} the near images are included without their phase factors, it is
$9.8\times10^{-4}$, no better{; and without} any correction it is $7.6\times10^{-2}$.
For $\ord=5${, the error is} $1.6\times10^{-7}$ with the complete correction and
$1.0\times10^{-3}$ with the direct terms only.

\emph{Zero-offset entry.} The self term \cref{eq:selfterm} relies on the zero-offset entry of the
table. If this entry is set to zero instead of $\Qp=-0.423-0.257j$, the error is
$1.2\times10^{-2}$ for both $\Delta=1/16$ and $\Delta=1/24$ ($\ord=3$), that is, it does not
decrease with the grid spacing, whereas the complete table gives $8.2\times10^{-5}$ and
$1.6\times10^{-5}$.

\emph{Table error.} To test \cref{cor:nu}, every entry of the table ($\Delta=1/16$, $\ord=3$) is
perturbed by a random error of modulus at most $\varepsilon$. The largest change of the potential
at the points is proportional to $\varepsilon$; it is $3.8\times10^{-3}$ for
$\varepsilon=10^{-4}$ and $4.1\times10^{-11}$ for $\varepsilon=10^{-12}$. The bound
\cref{eq:nuerr}, with {the upper bound $\Lambda\le(5/4)^3$} and $\|q\|_1=1.25\times10^{3}$, equals {$0.48$ and $4.8\times10^{-9}$}. It holds with a margin of about two orders of magnitude, because it assumes
that the errors of all entries add coherently.
\par\endgroup

\section{{Independent high-precision checks of singular entries}}
\label{sec:sm_independent}
{
We compare the double-precision implementation of \cref{eq:lerch,eq:Q1D,eq:Q2D,eq:Q3D,eq:Q1Dnpsp,eq:Q2Dnpsp,eq:Q3Dnpsp}
with separately implemented reference calculations at the target offsets.
We use $(L_x,L_y,L_z)=(1,2,3)$, $k_0=1-0.1j$, and Bloch components
$(0.3,0.7,0.4)$ along the applicable periodic axes. All wave numbers vanish
for the LGFs. The implementation uses a stopping tolerance of $10^{-14}$
and a maximum index parameter of 600. The errors in \cref{tab:sm_independent}
include input rounding, truncation, and floating-point evaluation.

\begin{table}[htbp]
\centering
\caption{{Comparison with high-precision references $g_*$. The first four
rows test the general Lerch formula away from the midpoint. The remaining
rows test self potentials.}}
\label{tab:sm_independent}
\small
\begin{tabular}{@{}llrr@{}}
\toprule
Entry & Reference method & $|g-g_*|$ & $|g-g_*|/|g_*|$\\
\midrule
1D PGF, $x/L_x=0.0137$ & Laplace integral & $7.77\times10^{-14}$ & $1.33\times10^{-14}$\\
1D PGF, $x/L_x=0.137$  & Laplace integral & $8.58\times10^{-15}$ & $1.36\times10^{-14}$\\
1D PGF, $x/L_x=0.318$  & Laplace integral & $3.41\times10^{-15}$ & $9.61\times10^{-15}$\\
1D PGF, $x/L_x=0.827$  & Laplace integral & $4.96\times10^{-15}$ & $9.28\times10^{-15}$\\
\midrule
1D PGF self & Direct image sum & $7.64\times10^{-18}$ & $4.90\times10^{-17}$\\
2D PGF self & Auxiliary 3D lattice & $7.27\times10^{-17}$ & $2.45\times10^{-16}$\\
3D PGF self & 3D Ewald sum & $1.34\times10^{-16}$ & $2.71\times10^{-16}$\\
1D LGF self & Logarithmic constant & $7.82\times10^{-17}$ & $4.24\times10^{-15}$\\
2D LGF self & Static 2D Ewald sum & $2.98\times10^{-17}$ & $1.48\times10^{-16}$\\
3D LGF self & Sum over planes & $1.44\times10^{-17}$ & $1.91\times10^{-16}$\\
\bottomrule
\end{tabular}
\end{table}

\emph{Wave case.} For $L_x=1$ and $0<x<1$, inserting
$1/r=\int_0^\infty e^{-tr}\,dt$ into the image sum and summing the
two geometric series gives, with $u=t+jk_0$,
\[
 g_*=\frac{1}{4\pi}\int_0^\infty
 \left(\frac{e^{-ux}}{1-e^{-u+jk_{x0}}}
 +\frac{e^{-u(1-x)-jk_{x0}}}{1-e^{-u-jk_{x0}}}\right)dt .
\]
The loss ensures absolute convergence. Direct image summation checks
the quadrature and gives the self term upon omitting the origin.
We compute the 3D self term by a fully periodic Ewald sum.
For the 2D self term we use another 3D Ewald sum with auxiliary
period 4 and zero phase in $z$, subtracting the noncentral planes
via \cref{eq:dG}. This bypasses the 2D finite-part routine.

\emph{Static case.} With the normalization of \cref{eq:lgf1}, the
regularized 1D image sum gives $(\gamma-\log(2L_x))/(2\pi L_x)$.
We compute the 2D self term by static Ewald summation and add the
noncentral planes for the zero-mean 3D value. With $A=L_xL_y$ and
$\xi_{mn}=2\pi\sqrt{(m/L_x)^2+(n/L_y)^2}$, the increment is
\[
 \frac{L_z}{12A}+\frac{1}{A}\sum_{m,n}'\frac{1}{\xi_{mn}(e^{L_z\xi_{mn}}-1)} .
\]

\emph{Reference stability.} We increased decimal precision from 55 to 80,
the image cutoff from 900 to 1400, and the Ewald and plane-sum cutoffs
as specified in \texttt{verify\_independent.py}. All ten reference values
changed by less than $2\times10^{-43}$ in absolute value. This is an
empirical stability check for the parameters tested.
}

\clearpage
\providecommand{\bibauth}[1]{\textsc{#1}}
\providecommand{\doiurl}[1]{\url{https://doi.org/#1}}

\end{document}